\documentclass[pdflatex,sn-mathphys-num]{sn-jnl}

\usepackage{graphicx}%
\usepackage{multirow}%
\usepackage{enumitem}%
\usepackage{amsmath,amssymb,amsfonts}%
\usepackage{amsthm}%
\usepackage{mathrsfs}%
\usepackage[title]{appendix}%
\usepackage{xcolor}%
\usepackage{textcomp}%
\usepackage{manyfoot}%
\usepackage{booktabs}%
\usepackage{algorithm}%
\usepackage{algorithmicx}%
\usepackage{algpseudocode}%
\usepackage{listings}%
\usepackage[section]{placeins}%
\usepackage{bm}%
\usepackage[ngerman,american]{babel}
\usepackage[utf8]{inputenc}
\usepackage[T1]{fontenc}
\usepackage{subcaption}
\usepackage{graphicx}
\usepackage{footnote}
\makesavenoteenv{algorithm}

\graphicspath{
	{Figures/}
}

\def\bu{{\boldsymbol u}}
\def\bv{{\boldsymbol v}}
   
\def\PP{\mathbb{P}}

\newcommand{\N}{\mathbb{N}}
\newcommand{\R}{\mathbb{R}}

\newcommand{\mt}{\theta}

\newcommand{\by}{{\bf y}}  

\newcommand{\la}{\langle}
\newcommand{\ra}{\rangle}
\newcommand{\be}{\begin{eqnarray}}
	\newcommand{\ee}{\end{eqnarray}}
\newcommand{\beno}{\begin{eqnarray*}\nonumber}
	\newcommand{\eeno}{\nonumber\end{eqnarray*}}
\newcommand{\barr}[1]{\begin{array}{#1}}
	\newcommand{\earr}{\end{array}}

\newcommand{\Hyp}[1]{{\rm(${\bf H}_{#1}$)}}

\newcommand{\Hypu}[1]{\rm{($\bf \widetilde{H}_{1}$)}}
\newcommand{\cP}{{\mathcal P}}	%
\newcommand{\cPp}{{\mathcal P}_{\texttt{prob}}}	%
\newcommand{\cPr}{{\mathcal P}_{\texttt{rob}}}	%
\newcommand{\Jp}{J_{\texttt{prob}}}	%
\newcommand{\Jr}{J_{\texttt{rob}}}	%
\newcommand{\cS}{\mathcal{S}}
\newcommand{\cO}{\mathcal{O}}
\newcommand{\cT}{\mathcal{T}}
\newcommand{\cF}{\mathcal{F}}

\newcommand{\cA}{\mathcal{A}}

\newcommand{\cG}{\mathcal{G}}

\newcommand{\cU}{\mathcal{U}}

\newcommand{\g}{\psi}

\newcommand{\bp}{{\boldsymbol p}}

\newcommand{\Co}{\overline{\text{co}}} 

\newcommand{\veps}{\varepsilon}
\newcommand{\ww}{\eta}

\newcommand{\frk}{\mathfrak}
\newcommand{\dl}[1]{\mathbb{#1}}
\renewcommand{\Re}{\dl{R}}

\newcommand{\argmax}{\mathop{\rm argmax}}

\newcommand{\supp}{\mathop{\rm supp}}

\newcommand{\pclarke}{\partial^{\tt C}}

\newcommand{\sph}{\dl{S}^{m-1}}
\newcommand{\kg}{\mathtt{k}}

\theoremstyle{thmstyleone}%
\newtheorem{theorem}{Theorem}[section]
\newtheorem{proposition}[theorem]{Proposition}%
\newtheorem{lem}[theorem]{Lemma}
\newtheorem{cor}[theorem]{Corollary}

\theoremstyle{thmstyletwo}%
\newtheorem{remark}{Remark}[section]%

\theoremstyle{thmstylethree}%
\newtheorem{definition}{Definition}[section]%

\begin{document}
	
	\title[Optimality conditions for probust and robust PDE-constrained optimization]{Subdifferential formulas and optimality conditions for probust and robust PDE-constrained optimization}

	\author[1]{\fnm{Wim}  \spfx{van} \sur{Ackooij}}\email{wim.van-ackooij@edf.fr}
	
	\author[2]{\fnm{Caroline} \sur{Geiersbach}}\email{caroline.geiersbach@aau.at}
	
	\author[3]{\fnm{Hasnaa} \sur{Zidani}}\email{hasnaa.zidani@insa-rouen.fr}
	
	\affil*[1]{\orgname{Électricité de France (EDF R\&D)}, \orgaddress{\street{7 Boulevard Gaspard Monge}, \city{Palaiseau}, \postcode{91120}, \country{France}}}
	
	\affil[2]{\orgdiv{Department of Mathematics}, \orgname{University of Klagenfurt}, \orgaddress{\street{Universitätsstraße 65-67}, \city{Klagenfurt}, \postcode{9020}, \country{Austria}}}
	
	\affil[3]{\orgdiv{INSA Rouen Normandie}, \orgname{Normandie University}, \orgaddress{\street{LMI UR 3226}, \city{Rouen}, \postcode{76000}, \country{France}}}
	
	
	\abstract{We consider a linear parabolic equation in which the control appears as a distributed source term and uncertainty affects the source term and the initial and boundary conditions. We focus on two related optimization problems. In the robust ``lookback'' problem, we minimize the worst-case value of the constraint function over a compact uncertainty set. In the probust ``maximum probability'' problem,  we maximize the probability of satisfying the state constraints.  In both problems, the state constraints are imposed pointwise in space and time. For elliptically distributed uncertainty and affine dependence of the PDE data on the random parameter, we derive an explicit formula for the Clarke subdifferential of the probability function. For the lookback problem, the subdifferential formula requires neither affine dependence of the PDE data on the uncertain parameter nor a probability distribution. Both subdifferential formulas involve adjoint equations with measure-valued source terms and terminal data. Numerical experiments illustrate the use of these formulas.}
	
	
	
	
	\maketitle
	
	\section{Introduction} 
	\label{sec:introduction}
	
	Many optimization problems involve uncertain data. Two classical approaches to dealing with uncertainty are robust optimization, which accounts for {\em worst-case} realizations, and {\em expectation-based} optimization, which focuses on average performance. Robust formulations may be overly conservative, whereas expectation-based formulations do not directly control the probability of constraint violations. Alternatives include risk measures (see \cite{Rockafellar2015,Kouri2018}) and probabilistic constraints.
	
	In this paper, we consider a linear parabolic equation on
	$Q=(0,T)\times\cO$ with a distributed control $\bu$ and a parameter
	$z\in\R^m$ that enters the coefficient of the control, the source term,
	and the initial and boundary data. Denoting by $\by^\bu_z$ the
	corresponding state, we impose the constraint
	$\Psi(t,x,\by^\bu_z(t,x),z)\le 0$ at every point $(t,x)$ of the closed
	cylinder $\overline Q$, for instance an upper bound on the state over the
	whole space--time domain.
	
	
	\paragraph{The lookback (robust) problem.}
	In the robust setting, we consider an uncertain parameter ranging over a compact set $\frk Z\subset\mathbb R^m$ and minimize the worst-case value of the constraint  function over 
	$\frk Z\times\overline Q$:
	\begin{equation}
		\min_{\bu\in\cU}\;
		\max_{z\in\frk Z}\,\max_{(t,x)\in\overline{Q}}
		\Psi\!\left(t,x,\by^{\bu}_z(t,x),z\right).
		\label{eq:lookback-intro}
	\end{equation}
	If the optimal value of~\eqref{eq:lookback-intro} is nonpositive, the
	optimal control satisfies the constraint for every $z\in\frk Z$. The
	name ``lookback'' refers to the maximum over the whole time horizon in the objective.
	
	
	\paragraph{The probabilistic (probust) problem.}
	Alternatively, the uncertainty may be modelled as a random vector $\xi$
	with a known distribution, and the probability that the constraint holds is maximized:
	\begin{equation}
		\max_{\bu\in\cU}\;
		\mathbb{P}\!\left[
		\max_{(t,x)\in\overline{Q}}
		\Psi\!\left(t,x,\by^{\bu}_\xi(t,x),\xi\right)\le 0
		\right].
		\label{eq:probust-intro}
	\end{equation}
	The constraint in~\eqref{eq:probust-intro} is probabilistic with respect
	to $\xi$ and robust with respect to $(t,x)\in\overline Q$. Constraints of
	this mixed type are called \emph{probust} in
	\cite{Adelhutte_Assmann_Gonzalez-Gradon_Gugat_Heitsch_Henrion_Liers_Nitsche_Schultz_Stingl_Wintergerst_2020,vanAckooij_Henrion_Perez-Aros_2019}.
	
	In both problems, a running cost on the control is added to the
	objective; see $(\cPp)$ and $(\cPr)$ in 
	Section~\ref{sec:problem-statement}. When $\Psi$ is convex with respect
	to the state and the running cost is convex, $(\cPr)$ is a convex
	problem, whereas the objective of $(\cPp)$ is not concave in general. The
	two problems lead to adjoint equations whose data are measures supported
	on the set of space--time points where the constraint is active. In both
	cases, an aggregation principle (Proposition~\ref{prop:convex_hull_M})
	replaces a family of pointwise adjoint states by a single adjoint state
	driven by a probability measure.
	
	For chance-constrained optimization in finite dimension, we refer to the
	monographs \cite{Pre:1995,ShaDenRus:2009} and to the survey
	\cite{vanAckooij_2020}. Differentiability properties of probability functions
	are studied in
	\cite{vanAckooij_Henrion_2014,%
		Hantoute_Henrion_Perez-Aros_2017}.
	Subdifferential formulas for probability functions acting on infinite
	systems of constraints, with a finite-dimensional decision variable, are
	derived in \cite{vanAckooij_Perez-Aros_2019}.
	
	For PDE-constrained problems, continuity and closedness of probability
	functions in infinite dimension are studied in
	\cite{Farshbaf-Shaker_Henrion_Homberg_2017}. Optimality conditions for
	convex stochastic problems in Banach spaces with almost sure state
	constraints are established in \cite{geiersbach2021}, and a
	Moreau--Yosida regularization of such constraints is analyzed in
	\cite{geiersbach2022}; related conditions for generalized Nash
	equilibrium problems are derived in \cite{Gahururu2022}. A Pontryagin
	principle for randomly perturbed semilinear parabolic equations under
	almost sure state constraints is obtained in
	\cite{visconti:hal-05385794}. On the numerical side, a smoothing convex
	approximation of chance constraints for elliptic systems is proposed in
	\cite{Geletu2020}, the control of a vibrating string with probabilistic
	terminal constraints is studied in \cite{FarshbafShaker2020}, and the
	spherical--radial decomposition of probability functions is used in
	\cite{Henrion_Stadler_Wechsung_2025}. We refer to the survey
	\cite{Heinkenschloss2025} for further references.
	
	The closest works are \cite{geiersbach2024optimality},
	\cite{Geiersbach2025} and \cite{vanAckooij2024}. In
	\cite{geiersbach2024optimality}, optimality conditions are derived for an
	elliptic control problem with a random state constraint imposed pointwise
	in space, in probabilistic and in almost sure form. The robust
	formulation of \cite{geiersbach2024optimality} is the starting point of
	the lookback problem considered here. In \cite{Geiersbach2025}, an exact
	formula for the Clarke subdifferential of the probability function is
	established in the same elliptic setting. Neither work expresses this
	subdifferential through adjoint states with measure data. In
	\cite{vanAckooij2024}, Pontryagin principles are derived for
	probabilistic control problems governed by a linear evolution equation,
	with a constraint on the final state of the form
	$\PP[\Psi(\by^\bu_\xi(T))\le 0]$. For each realization of $\xi$, this is
	a single inequality, and the subdifferential involves adjoint states in
	$L^{s'}$. In~\eqref{eq:probust-intro}, the constraint is imposed at every
	$(t,x)\in\overline Q$: the probability function acts on an infinite
	system of inequalities in the sense of \cite{vanAckooij_Perez-Aros_2019},
	and the adjoint states in its Clarke subdifferential have measure data
	supported on the active space--time sets.
	
	
	The main contributions are the following.
	\begin{itemize}
		\item[(i)] For elliptically symmetric distributions and data depending
		affinely on $\xi$, we give a formula for the Clarke subdifferential of
		the probability function in~\eqref{eq:probust-intro} on $L^s(Q)$
		(Theorem~\ref{Th.Derv_J_1} and Corollary~\ref{Cor.Derv_J_1}) and express its elements in terms of adjoint states with measure data supported on the active space–time sets 
		(Theorem~\ref{Th.Deriv_J_adjoint}).
		
		\item[(ii)] Using this adjoint representation, we establish Pontryagin-type necessary optimality conditions for 
		$(\cPp)$ (Theorem~\ref{thm:probust-optimality}).
		
		\item[(iii)] For the lookback problem, we express the Clarke
		subdifferential of the objective through adjoint states with measure
		data, by disintegrating the measures on the active set
		(Lemma~\ref{lem:clarke-subdifferential} and
		Theorem~\ref{thm:subdifferential-lookback-measure-adjoint-form}), and we
		derive the corresponding optimality conditions
		(Theorem~\ref{thm:lookback-optimality}). No structural assumption on the
		dependence of the data on $z$ is needed.
		
		\item[(iv)] We solve both problems for a one-dimensional heat equation
		with a projected subgradient method. For $(\cPp)$, the subgradients are
		computed from the spherical--radial decomposition of the probability
		function; for $(\cPr)$, the set $\frk Z$ is sampled by a quasi-Monte
		Carlo sequence. We also examine the influence of the sample size, of the
		correlation of the noise, and of the choice of the measure in the
		adjoint equation.
	\end{itemize}
	
	The paper is organized as follows. Section~\ref{sec:problem-statement}
	introduces the model, the assumptions, and the two control problems.
	Section~\ref{sec:state-and-adjoint} collects the properties of the state
	equation and of the adjoint states with measure data.
	Sections~\ref{sec:probust-oc-problem} and~\ref{sec:lookback} are devoted 
	to the probust and the lookback problems, respectively, and 
	Section~\ref{sec:numerics} to the numerical experiments.

	\section{Statement of the problem}
	\label{sec:problem-statement}
	\subsection{Notations}
	\label{sec:notations}

	Let $X$ be a Banach space with dual $X'$ and duality pairing
	$\la\cdot,\cdot\ra_{X',X}$. For $S\subset X$, we denote by
	$\overline S$ the closure of $S$, by $\operatorname{co}S$ its convex
	hull, and by $\overline{\operatorname{co}}\,S$ the closure of
	$\operatorname{co}S$. On $\R^d$, $|\cdot|$ is the Euclidean norm and
	$v^{\sf T}$ is the transpose of $v$.
	
	For a compact metric space $K$, $C(K)$ is the space of continuous
	real-valued functions on $K$ with the maximum norm, and $\cP(K)$ is the
	set of Borel probability measures on $K$. We endow $\cP(K)$ with the
	topology of weak convergence of measures, for which $\cP(K)$ is compact
	and metrizable. The support of $\mu\in\cP(K)$ is denoted by
	$\supp(\mu)$.
	
	Let $(\cS,\frk S,\nu)$ be a $\sigma$-finite measure space and $Y$ a
	Banach space. For $r\in[1,\infty)$, the Bochner space $L^r_\nu(\cS;Y)$ is
	the space of (classes of $\nu$-a.e.\ equal) strongly $\nu$-measurable
	functions $F\colon\cS\to Y$ such that
	$$
	\|F\|_{L^r_\nu(\cS;Y)}:=\Big(\int_{\cS}\|F(x)\|_Y^r\,d\nu(x)\Big)^{1/r}<\infty .
	$$
	If $\nu$ is the Lebesgue measure, we write $L^r(\cS;Y)$, and we set
	$L^r(\cS):=L^r(\cS;\R)$. For $r\in[1,\infty)$, the dual of $L^r_\nu(\cS)$
	is identified with $L^{r'}_\nu(\cS)$, where $1/r+1/r'=1$. In a Banach
	space, a convex set has the same closure in the weak and in the strong
	topology (Mazur's theorem).
	
	A function $F\colon\cS\times Y\to\R$ is a \emph{Carathéodory function} if
	$F(\cdot,y)$ is measurable for every $y\in Y$ and $F(x,\cdot)$ is
	continuous for $\nu$-a.e.\ $x\in\cS$.
	
	If $Y'$ is separable and $A\colon\cS\rightrightarrows Y'$ is a set-valued
	map, we set
	$$
	\int_{\cS}A(\ww)\,d\nu(\ww)
	:=\Big\{\int_{\cS}\vartheta(\ww)\,d\nu(\ww) :\
	\vartheta\in L^1_\nu(\cS;Y'),\ \vartheta(\ww)\in A(\ww)
	\text{ for $\nu$-a.e. }\ww\in\cS\Big\}.
	$$
	
	Let $Y$ be a Banach space and let $F\colon Y\to\R$ be Lipschitz
	continuous near $u\in Y$. The \emph{Clarke generalized directional
		derivative} of $F$ at $u$ in the direction $v\in Y$ is
	$$
	F^\circ(u;v)
	:=\limsup_{\substack{w\to u\\ \tau\downarrow 0}}
	\frac{F(w+\tau v)-F(w)}{\tau},
	$$
	and the \emph{Clarke subdifferential} of $F$ at $u$ is the nonempty,
	convex and weak$^*$-compact set
	$$
	\pclarke F(u)
	:=\left\{\vartheta\in Y'\;\Big|\;
	\langle\vartheta,v\rangle_{Y',Y}\le F^\circ(u;v)
	\quad\forall\,v\in Y\right\}.
	$$
	The function $F$ is \emph{regular} at $u$ if the directional derivative
	$F'(u;v)$ exists and equals $F^\circ(u;v)$ for every $v\in Y$. If $F$ is
	continuously Fréchet differentiable near $u$, then $F$ is regular at $u$ and
	$\pclarke F(u)=\{DF(u)\}$; if $F$ is convex and continuous, $\pclarke F(u)$ is
	the subdifferential of convex analysis; see
	\cite{Clarke_1987}. For a function of several variables, $\pclarke_\bu$
	denotes the Clarke subdifferential with respect to the variable $\bu$.
	The normal cone to a closed convex set $C\subset Y$ at $u\in C$ is
	$N_C(u):=\{\vartheta\in Y' :\ \langle\vartheta,v-u\rangle_{Y',Y}\le 0\ 
	\ \forall\, v\in C\}$.
	
	
	\subsection{Control systems with uncertainty}
	Let $\cO\subset\R^N$, $N\ge1$, be a bounded open set with a boundary of class
	$C^{2,\beta}$ for some $\beta\in (0,1)$, lying on one side of its boundary, and let
	$T>0$. We set 
	$$
	Q:=(0,T)\times\mathcal{O},
	\qquad
	\Sigma_Q:=(0,T)\times\partial\mathcal{O}.
	$$
	Throughout the paper, the exponent $s\in(N/2+1,\infty)$ with $s\ge 2$ is 
	fixed. We denote by $H^1(\cO)$ the usual Sobolev space of functions on $\cO$ whose first derivatives are square-integrable, 
	equipped with the scalar product
	$$
	\la u , v \ra_{H^1(\cO)} = \int_\cO u(x)v(x) \, dx + \int_\cO \nabla u(x)\cdot \nabla v(x) \, dx
	$$
	and the associated norm $\lVert u \rVert_{H^1(\cO)} = \langle u,u\rangle_{H^1(\cO)}^{1/2}$.
	The Hilbert space
	$W(0,T;H^1(\cO),(H^1(\cO))')=\Big\{y\in L^2(0,T;H^1(\cO))\mid\ \frac{d y}{d {t}}\in L^2\big(0,T;(H^1(\cO))'\big)\Big\}$
	will be denoted by $W(0,T)$. 
	We set
	$$
	Y_s := \big\{\, v\in W(0,T)\cap C(\overline Q) \;:\; 
	\partial_t v-\Delta v\in L^s(Q) \,\big\},
	$$ 
	where $\partial_t v-\Delta v$ is understood in the sense of distributions
	in $Q$, with the norm
	$\|v\|_{Y_s} := \|v\|_{W(0,T)}+\|v\|_{C(\overline Q)}
	+\|\partial_t v-\Delta v\|_{L^s(Q)}$.
	Consider the state equation
	\begin{equation}\label{eq.State}
		\begin{cases}
			\partial_t \by
			= \Delta\by + a\,\by + b(\cdot,\cdot,z)\,\bu + f(\cdot,\cdot,z),
			& \text{in } Q,\\[2pt]
			\by = g(\cdot,\cdot,z),
			& \text{on } \Sigma_Q,\\[2pt]
			\by(0,\cdot) = g(0,\cdot,z),
			& \text{in } \cO,
		\end{cases}
	\end{equation}
	where $\bu$ is the control and $z\in\R^m$ is a parameter.
	Let $U\subset\R$ 
	be nonempty, closed and convex. The set of admissible controls is
	$$
	\cU
	:=\{\bu\in L^s(Q) :\ \bu(t,x)\in U
	\text{ for a.e.~}(t,x)\in Q\}.
	$$
	\begin{align*}
		\mbox{\Hyp{0}}\hspace{0.2cm} &
		a\in L^s(Q) \ \text{with } a\le a_0 \ \text{a.e. in }Q\ \text{for some } a_0\in\R. \ 
		\text{For every } z\in\R^m,
		\ b(\cdot,\cdot,z)\in L^\infty(Q),
		\\
		&
		f(\cdot,\cdot,z)\!\in\! L^s(Q),
		\  \text{and } g(\cdot,\cdot,z) \text{ is the restriction to } \Sigma_Q\cup(\{0\}\times\overline\cO)
		\text{ of a function } \\
		& \hat g(\cdot,\cdot,z)\in Y_s. \ \ 
		\text{Finally, the mappings } 
		z\mapsto b(\cdot,\cdot,z),\
		z\mapsto f(\cdot,\cdot,z),\
		z\mapsto \hat g(\cdot,\cdot,z)
		\\
		& \text{are continuous from }\R^m\text{ into }
		L^\infty(Q),\ L^s(Q),\ \text{and } Y_s,
		\text{ respectively.}
	\end{align*}
	Every function of the anisotropic Sobolev space
	$W^{2,1}_s(Q):=\{v\in L^s(Q):\ \partial_t v,\ \partial_{x_i}v,\
	\partial^2_{x_ix_j}v\in L^s(Q),\ 1\le i,j\le N\}$ belongs to $Y_s$, since
	$W^{2,1}_s(Q)\subset C(\overline Q)$ for $s>N/2+1$
	\cite[Chapter~II, \S3]{LSU1968}. In particular, $g\equiv 0$ is
	admissible.
	
	For every $\bu\in L^s(Q)$ and $z\in\R^m$, we denote by
	$\cG(\bu,z)=\by^\bu_z$ the solution of~\eqref{eq.State}; its existence,
	uniqueness and regularity are recalled in
	Proposition~\ref{prop:wellposed_Lip_u}.
	
	Part of the analysis uses the following structural assumption.
	\begin{subequations}\label{eq.structure}
		\begin{align}
			\hspace*{-0mm} 
			\mbox{\Hyp{\text{aff}}}\hspace{0.3cm} & 
			\text{Assume that the coefficients }
			b, \ f, \text{ and } \hat g \text{ depend affinely on the uncertainty variable } z: \nonumber 
			\\
			& b(t,x,z)=b_0(t,x) + \sum_{i=1}^m b_i(t,x)z_i,\qquad f(t,x,z) = f_0(t,x) + \sum_{i=1}^m f_i(t,x)z_i, \\
			&  \hat g(t,x,z) = \hat g_0(t,x) + \sum_{i=1}^m \hat g_i(t,x) z_i,
			\\ 
			& \mbox{where the functions $b_i$, $f_i$, and $\hat g_i$ satisfy the
				regularity conditions stated in \Hyp{0}}. \nonumber
		\end{align}
	\end{subequations}
	We denote by $g_i$ the restriction of $\hat g_i$ to
	$\Sigma_Q\cup(\{0\}\times\overline\cO)$.
	Under \Hyp{\mathrm{aff}}, the continuity requirements of \Hyp{0} hold.
	This structure arises, for instance, when the random fields entering the
	data are replaced by a truncated Karhunen--Loève expansion.
	
	\subsection{Formulation of the control problems}
	We consider a constraint function
	$\Psi\colon[0,T]\times\overline{\mathcal{O}}\times\R
	\times\R^m\to\R$ and a running cost
	$\ell\colon Q\times\R\to\R$
	satisfying the following assumptions.
	\begin{align*}
		\hspace*{-0mm} 
		\mbox{\Hyp{\Psi_{\mathrm{lb}}}}\hspace{0.3cm}
		& \Psi\text{ is continuous on its stated domain.}
		\text{ For each fixed }(t,x,z),\ \Psi\text{ is  }C^1\text{ in }y,\  \text{and } \Psi'_y\text{ is }\\
		& \text{continuous on the full domain.}
		\text{ There exist }C_\Psi>0\text{ and }n\ge1\text{ such that}\\[-1mm]
		& |\Psi'_y(t,x,y,z)|\le C_\Psi(1+|y|^{n-1}) \quad \text{for every } (t,x,y,z)\in [0,T]\times \overline\cO\times\R \times \R^m.
	\end{align*}
	For the probust problem, we additionally assume:
	\begin{align*}
		\mbox{\Hyp{\Psi}}\hspace{0.3cm}
		& \text{\Hyp{\Psi_{\mathrm{lb}}} holds and, for every }(t,x),\
		(y,z)\mapsto\Psi(t,x,y,z) \text{ is convex and continuously}\hspace{0.8cm}\\
		& \text{differentiable on }\R\times\R^m;\ 
		\Psi'_z\text{ is continuous on } [0,T]\times\overline\cO\times\R\times\R^m.
	\end{align*}
	For both problems, we impose the following assumption on the running cost.
	\begin{align*}
		\mbox{\Hyp{\ell}}\hspace{0.3cm}
		& \ell\colon Q\times\R\to\R
		\text{ is a Carathéodory function, continuously Fréchet }\text{differentiable w.r.t.~$u$.}\\
		& \text{There exists }C_{\ell}>0\text{ such that for every }
		(t,x)\in Q\text{ and every }u\in\R,\\
		& \hspace{1cm}
		|\ell(t,x,u)|\le C_\ell(1+|u|^q),
		\qquad
		|\ell'_u(t,x,u)|\le C_\ell(1+|u|^{q-1}),\\
		& \text{for some }1\le q\le s,\text{ where }\ell'_u\text{ denotes
			the partial derivative of }\ell\text{ w.r.t.\ }u.
	\end{align*}
	
	Since $q\le s$, the functional $\bu\mapsto\int_Q \ell(t,x,\bu(t,x))\,dx\,dt$ is
	continuously Fréchet differentiable on $L^s(Q)$, and its derivative
	at $\bu$ is $\ell'_u(\cdot,\cdot,\bu)\in L^{s'}(Q)$. A typical example is
	$\ell(t,x,u)=\frac{\gamma}{2}|u-\bu_d(t,x)|^2$ with $\gamma>0$ and 
	$\bu_d\in L^\infty(Q)$.

	\subsubsection{Probust control problem} 
	\label{sec:probust-control-problem}
	Let $(\Omega,\cF,\PP)$ be a complete probability space and let 
	$\xi\colon\Omega\to\R^m$ be a random vector. 
	Consider 
	\begin{equation}\label{eq.state_uncertainty}
		\begin{cases}
			\partial_t\by
			=\Delta\by+a\,\by+b(\cdot,\cdot,\xi(\omega))\,\bu+f(\cdot,\cdot,\xi(\omega)),
			&\text{in }Q,\\[2pt]
			\by=g(\cdot,\cdot,\xi(\omega)),
			&\text{on }\Sigma_Q,\\[2pt]
			\by(0,\cdot)=g(0,\cdot,\xi(\omega)),
			&\text{in }\cO.
		\end{cases}
	\end{equation}
	The control $\bu$ is deterministic; it is chosen before the realization of $\xi$
	is known. The state associated with $\bu$ and the realization $\xi(\omega)$ is
	$\by^\bu_{\xi(\omega)}=\cG(\bu,\xi(\omega))$,
	where $\cG\colon L^s(Q)\times\R^m\longrightarrow W(0,T)\cap C(\overline{Q})$ is the
	control-to-state map of~\eqref{eq.State}, see
	Proposition~\ref{prop:wellposed_Lip_u}.
	\begin{definition}\label{def.EllipticDistribution}
		An $m$-dimensional random vector has an \emph{elliptically symmetric}
		distribution with mean $e\in\R^m$ and positive  definite scatter\footnote{covariance-like} matrix
		$\Sigma\in\R^{m\times m}$ if it has a density of the form
		$$
		z\longmapsto c_\kg\,\kg\big((z-e)^{\sf T}\Sigma^{-1}(z-e)\big),\qquad z\in\R^m,
		$$
		where $c_\kg>0$ is a normalizing constant and the \emph{generator}
		$\kg\colon\!\R_+\!\to\!\R_+$ satisfies $\int_0^\infty \!r^{m/2}\,\kg(r)\!dr\!<\!\infty$.
	\end{definition}
	The Gaussian distribution corresponds to $\kg(r)= e^{-r/2}$, and the
	multivariate Student distribution with $d>2$ degrees of freedom to
	$\kg(r) = (1 + r/d)^{-(m+d)/2}$.
	\begin{align*}
		\mbox{\Hyp{\xi}}\hspace{0.3cm}
		& \xi\text{ is an $m$-dimensional random vector with an
			elliptically symmetric distribution with}\\
		& \text{mean 0, positive definite scatter matrix $\Sigma\in\R^{m\times m}$ and continuous}\\
		& \text{generator $\kg$}.
	\end{align*}
	The request on the generator $\kg$ that $\int_0^\infty r^{\frac{m}{2}}\kg(r)dr < \infty$ actually ensures that $\xi$ has a finite second moment. 
	A nonzero mean $e\in\R^m$ reduces to this case under
	\Hyp{\mathrm{aff}}: it suffices to replace $b_0$, $f_0$, $\hat g_0$ by
	$b(\cdot,\cdot,e)$, $f(\cdot,\cdot,e)$, $\hat g(\cdot,\cdot,e)$ and
	$\Psi(t,x,y,z)$ by $\Psi(t,x,y,e+z)$.
	For $\bu\in L^s(Q)$, set
	$$
	\Jp(\bu):=
	\mathbb{P}\!\left[
	\max_{(t,x)\in\overline{Q}}
	\Psi\!\left(t,x,\mathcal{G}(\bu,\xi)(t,x),\xi\right)
	\le 0
	\right]
	-\int_Q \ell(t,x,\bu(t,x))\,dx\,dt .
	$$
	The probust control problem reads
	$$
	\max_{\bu\in\cU}\ \Jp(\bu).
	\eqno{(\cPp)}
	$$
	
	\subsubsection{Robust control problem (lookback)}
	Let $\frk{Z}\subset\R^m$ be a nonempty compact set. For $\bu\in L^s(Q)$, set
	$$
	\Jr(\bu):=
	\max_{z\in\frk{Z}}
	\max_{(t,x)\in\overline{Q}}
	\Psi\!\left(t,x,\mathcal{G}(\bu,z)(t,x),z\right)
	+\int_Q \ell(t,x,\bu(t,x))\,dx\,dt .
	$$
	The lookback control problem reads
	$$
	\min_{\bu\in\cU}\ \Jr(\bu).
	\eqno{(\cPr)}
	$$
	Section~\ref{sec:probust-oc-problem} studies $(\cPp)$ under \Hyp{0},
	\Hyp{\mathrm{aff}}, \Hyp{\Psi}, \Hyp{\xi} and \Hyp{\ell}.
	Section~\ref{sec:lookback} studies $(\cPr)$ under \Hyp{0},
	\Hyp{\Psi_{\mathrm{lb}}} and \Hyp{\ell} only.

	\section{State and adjoint equations} \label{sec:state-and-adjoint}

	\subsection{Well-posedness and sensitivity of the state equation}
	\label{sec:wellposedness}
	For $F\in L^s(Q)$, we denote by $\zeta_F$ the solution of
	\begin{equation}\label{eq:zeta_w}
		\begin{cases}
			\partial_t\zeta_F-\Delta\zeta_F-a\zeta_F=F, & \text{in }Q,\\
			\zeta_F=0, & \text{on }\Sigma_Q,\\
			\zeta_F(0,\cdot)=0, & \text{in }\mathcal O.
		\end{cases}
	\end{equation}
	Under \Hyp{0}, this problem has a unique weak solution 
	$\zeta_F\in W(0,T)\cap C(\overline Q)$, 
	satisfying the prescribed homogeneous boundary and initial conditions. 
	Moreover, there exists a constant $C_\zeta>0$ such that
	\begin{equation}\label{eq:est-zeta}
		\|\zeta_F\|_{W(0,T)}+\|\zeta_F\|_{C(\overline Q)}
		\leq C_\zeta\|F\|_{L^s(Q)}
		\qquad\forall\, F\in L^s(Q),
	\end{equation}
	see \cite{Casas1997,RaymondZidani1999,AradaRaymond2002a}. In particular,
	$F\mapsto\zeta_F(t,x)$ is a continuous linear form on $L^s(Q)$ for every
	$(t,x)\in\overline Q$.
	
	\begin{proposition}[Well-posedness and Lipschitz dependence on $\bu$]
		\label{prop:wellposed_Lip_u}
		Assume \Hyp{0}. For every $z\in\R^m$ and every $\bu\in L^s(Q)$, the state equation~\eqref{eq.State}
		admits a unique weak solution
		$\by^\bu_z\in W(0,T)\cap C(\overline{Q})$.
		Moreover, the associated control-to-state map
		$$
		\cG(\cdot,z)\colon L^s(Q)\longrightarrow W(0,T)\cap C(\overline{Q}),
		\qquad\cG(\bu,z)=\by^\bu_z,
		$$
		satisfies the following properties.
		\begin{itemize}
			\item[(i)] For every $R>0$, there exists $C_R>0$ such that, for every
			$\bu,\bv\in L^s(Q)$ and every $z\in\R^m$ with $|z|\le R$,
			\begin{subequations}\label{eq.est.state}
				\begin{eqnarray}
					&&\|\cG(\bu,z)\|_{C(\overline{Q})}
					\le C_R\big(1+\|\bu\|_{L^s(Q)}\big),
					\label{eq.est.state1}\\[2pt]
					&&\|\cG(\bu,z)-\cG(\bv,z)\|_{C(\overline{Q})}
					\le C_R\,\|\bu-\bv\|_{L^s(Q)}.
					\label{eq.est.state2}
				\end{eqnarray}
			\end{subequations}
			Under \Hyp{\mathrm{aff}}, one can take $C_R=C_0(1+R)$ for some $C_0>0$.
			\item[(ii)] The mapping $(\bu,z)\longmapsto\cG(\bu,z)$ is continuous
			from $L^s(Q)\times\R^m$ into $W(0,T)\cap C(\overline{Q})$.
		\end{itemize}
	\end{proposition}
	
	Writing $\by^\bu_z=\hat g(\cdot,\cdot,z)+w$, the function $w$ solves a problem with homogeneous
	boundary and initial data and a source term in $L^s(Q)$. The result then follows from
	standard parabolic theory; see, e.g., \cite{RaymondZidani1999,Casas1997,AradaRaymond2002a}. 
	\paragraph{Differentiability with respect to the control.}
	Under \Hyp{0}, the state equation is affine in $\bu$. 
	Hence, for every
	fixed $z\in\R^m$, the mapping $\bu\longmapsto\cG(\bu,z)$ is Fréchet
	differentiable from $L^s(Q)$ into $W(0,T)\cap C(\overline{Q})$, and
	$$
	D_\bu\cG(\bu,z)\bv=\zeta_{b(\cdot,\cdot,z)\bv}
	\qquad\forall\,\bu,\bv\in L^s(Q),
	$$
	where $\zeta_{b(\cdot,\cdot,z)\bv}$ is the solution of~\eqref{eq:zeta_w}
	with $F=b(\cdot,\cdot,z)\bv\in L^s(Q)$.
	
	\paragraph{Differentiability with respect to the uncertainty.}
	Assume \Hyp{\mathrm{aff}}. For $\bu\in L^s(Q)$ and $i=1,\ldots,m$, let
	$X^\bu_i\in W(0,T)\cap C(\overline Q)$ be the solution of
	\begin{equation}\label{eq.Lin-state_z}
		\begin{cases}
			\partial_t X^\bu_i
			=\Delta X^\bu_i+a\,X^\bu_i+b_i\,\bu+f_i,
			&\text{in }Q,\\[2pt]
			X^\bu_i=g_i,
			&\text{on }\Sigma_Q,\\[2pt]
			X^\bu_i(0,\cdot)=g_i(0,\cdot),
			&\text{in }\cO.
		\end{cases}
	\end{equation}
	By linearity of~\eqref{eq.State} and by~\eqref{eq.structure},
	$$
	\cG(\bu,z)=\cG(\bu,0)+\sum_{i=1}^m z_i\,X^\bu_i
	\qquad\forall\, z\in\R^m,
	$$
	so that $z\mapsto\cG(\bu,z)$ is affine and
	$D_z\cG(\bu,z)\,h=\sum_{i=1}^m h_i\,X^\bu_i$ for $h\in\R^m$. By
	Proposition~\ref{prop:wellposed_Lip_u}, applied with the data
	$(b_i,f_i,\hat g_i)$, the mappings $\bu\mapsto X^\bu_i$ are affine and
	continuous from $L^s(Q)$ into $W(0,T)\cap C(\overline Q)$. We set
	\begin{equation}\label{X_u}
		X^\bu(t,x):=\bigl(X^\bu_1(t,x),\ldots,X^\bu_m(t,x)\bigr)\in\R^m,
		\qquad(t,x)\in\overline{Q}.
	\end{equation}
	
	\subsection{Adjoint equations with measure data}
	\label{sec:adjoint-measure}
	
	The sensitivity analysis of the probability functional requires
	adjoint states driven by measure-valued source terms or terminal
	data.
	
	Let $\varphi\in C(\overline Q)$. For $(t,x)\in(0,T]\times\cO$, we consider
	the backward parabolic problem
	\begin{equation}\label{eq.adjoint_tx_varphi}
		\begin{cases}
			-\partial_\tau\bp
			=\Delta\bp+a\,\bp,
			&\text{in }(0,t)\times\cO,\\[2pt]
			\bp=0,
			&\text{on }(0,t)\times\partial\cO,\\[2pt]
			\bp(t,\cdot)=\varphi(t,x)\,\delta_x,
			&\text{in }\cO,
		\end{cases}
	\end{equation}
	extended by $0$ on $(t,T)\times\cO$, where $\tau$ denotes the time variable
	and $\delta_x$ is the Dirac measure at $x$. Since the terminal datum is a
	measure, \eqref{eq.adjoint_tx_varphi} is understood in the sense of
	transposition: $\bp\in L^{s'}(Q)$ is a \emph{transposition solution}
	of~\eqref{eq.adjoint_tx_varphi} if
	\begin{equation}\label{eq:def-transposition}
		\la\bp,F\ra_{L^{s'},L^s}=\varphi(t,x)\,\zeta_F(t,x)
		\qquad\forall\,F\in L^s(Q),
	\end{equation}
	where $\zeta_F$ is the solution of the linear equation \eqref{eq:zeta_w}.
	\begin{proposition}[Existence, uniqueness, and weak continuity]
		\label{prop:adjoint-existence}
		Assume \Hyp{0} and let $\varphi\in C(\overline Q)$. For every
		$(t,x)\in(0,T]\times\cO$, problem~\eqref{eq.adjoint_tx_varphi} admits a
		unique transposition solution $\bp^{t,x}\in L^{s'}(Q)$, and
		\begin{equation}\label{eq.est.p.general}
			\|\bp^{t,x}\|_{L^{s'}(Q)}\le C_\zeta\,|\varphi(t,x)|,
		\end{equation}
		where $C_\zeta$ is the constant in~\eqref{eq:est-zeta}. Setting
		$\bp^{t,x}:=0$ if $t=0$ or $x\in\partial\cO$, the mapping
		$(t,x)\mapsto\bp^{t,x}$ is weakly continuous from $\overline Q$ into
		$L^{s'}(Q)$.
	\end{proposition}
	For existence and uniqueness, see~\cite{AradaRaymond2002a,RaymondZidani1999}.
	Since $\zeta_F$ vanishes on $(\{0\}\times\overline\cO)\cup([0,T]\times\partial\cO)$,
	\eqref{eq:def-transposition} holds with $\bp=\bp^{t,x}$ for every
	$(t,x)\in\overline Q$. Hence, for every $F\in L^s(Q)$,
	$\la\bp^{t,x},F\ra_{L^{s'},L^s}=\varphi(t,x)\,\zeta_F(t,x)$ depends
	continuously on $(t,x)\in\overline Q$, which gives the weak continuity.

	\subsection{Properties of the composite function}
	\label{sec:composite}
	%
	We define
	$$
	\g(t,x,\bu,z)
	:=\Psi\!\left(t,x,\cG(\bu,z)(t,x),z\right),
	\qquad
	(t,x,\bu,z)\in\overline{Q}\times L^s(Q)\times\R^m.
	$$
	For fixed $(\bu,z)$, we denote by $\bp^{t,x}_z$ the adjoint state
	$\bp^{t,x}$ associated with the weight
	\begin{equation}\label{eq:weight-psi}
		\varphi(t,x)
		=\Psi'_y\!\left(t,x,\by^\bu_z(t,x),z\right).
	\end{equation}
	
	\begin{proposition}
		\label{prop:psi-properties}
		Assume \Hyp{0} and \Hyp{\Psi_{\mathrm{lb}}}.
		\begin{enumerate}[label=(\roman*)]
			
			\item
			The mapping
			$(t,x,\bu,z)\longmapsto\g(t,x,\bu,z)$ is continuous on
			$\overline Q\times L^s(Q)\times\R^m$.
			
			\item
			Fix $z\in\R^m$ and $\bu\in L^s(Q)$.
			For every $(t,x)\in\overline Q$, the adjoint state
			$\bp_z^{t,x}$ defined
			by~\eqref{eq.adjoint_tx_varphi}--\eqref{eq:weight-psi}
			satisfies
			\begin{equation}
				\label{eq.est.p}
				\|\bp_z^{t,x}\|_{L^{s'}(Q)}
				\leq
				C_\zeta
				\left|
				\Psi'_y\!\left(t,x,\by_z^\bu(t,x),z\right)
				\right|.
			\end{equation}
			Moreover, under \Hyp{\mathrm{aff}}, there exists $C_1>0$ such that
			\begin{equation}
				\label{eq.est.p_G}
				\|\bp_z^{t,x}\|_{L^{s'}(Q)}
				\leq
				C_1
				\bigl(1+\|\bu\|_{L^s(Q)}\bigr)^{n-1}
				(1+|z|)^{n-1}.
			\end{equation}
			The constant $C_1$ is independent of
			$(t,x)$, $\bu$, and $z$.
			
			\item
			For every $(t,x,z)\in\overline Q\times\R^m$, the mapping
			$\bu\longmapsto\g(t,x,\bu,z)$ is continuously Fréchet differentiable
			on $L^s(Q)$, and
			\begin{equation}
				\label{eq:DuPsi_adjoint}
				D_\bu\g(t,x,\bu,z)
				=
				b(\cdot,\cdot,z)\,\bp_z^{t,x}
				\quad\text{in }L^{s'}(Q).
			\end{equation}
			In particular,
			$D_\bu\g(t,x,\bu,z)=0$ if $t=0$ or $x\in\partial\cO$.
			
			\item
			The mapping
			$$
			(t,x,\bu,z)
			\longmapsto
			D_\bu\g(t,x,\bu,z)
			$$
			is continuous from
			$\overline Q\times L^s(Q)\times\R^m$ into
			$L^{s'}(Q)$ endowed with its weak topology.
			Moreover, for every bounded subset $B\subset L^s(Q)$ and every
			compact subset $K\subset\R^m$, there exists $C_{B,K}>0$ such that
			$$
			\|D_\bu\g(t,x,\bu,z)\|_{L^{s'}(Q)}
			\leq C_{B,K}
			$$
			for every
			$(t,x,\bu,z)\in\overline Q\times B\times K$.
			
			\item
			Assume in addition \Hyp{\mathrm{aff}} and \Hyp{\Psi}. For 
			every 
			$(t,x)\in\overline Q$, the mapping $(\bu,z)\longmapsto\g(t,x,\bu,z)$ is 
			continuously Fréchet differentiable on $L^s(Q)\times\R^m$. Moreover, the mapping
			$(t,x,\bu,z)\longmapsto D_z\g(t,x,\bu,z)$ is 
			continuous on
			$\overline Q\times L^s(Q)\times\R^m$. For every  $(t,x,\bu)$, the mapping
			$z\longmapsto\g(t,x,\bu,z)$ is convex, and
			\begin{equation}
				\label{eq:DzPsi}
				\begin{aligned}
					D_z\g(t,x,\bu,z)\cdot h
					={}&
					\Psi'_y\!\left(t,x,\by_z^\bu(t,x),z\right)
					X^\bu(t,x)\cdot h
					\\
					&+
					\Psi'_z\!\left(t,x,\by_z^\bu(t,x),z\right)^{\mathsf T}h,
					\qquad h\in\R^m,
				\end{aligned}
			\end{equation}
			where the components of $X^\bu$ solve~\eqref{eq.Lin-state_z}.
		\end{enumerate}
	\end{proposition}
	
	\begin{proof}
		\textit{(i)} This follows from Proposition~\ref{prop:wellposed_Lip_u} and the continuity of $\Psi$.
		
		\textit{(ii)}
		Estimate~\eqref{eq.est.p} follows directly from
		Proposition~\ref{prop:adjoint-existence}, with
		$\varphi(t,x)=\Psi'_y\!\left(t,x,\by_z^\bu(t,x),z\right)$. Under \Hyp{\mathrm{aff}}, estimate~\eqref{eq.est.state1} gives
		$$
		\|\by_z^\bu\|_{C(\overline Q)}
		\leq
		C_0(1+|z|)
		\bigl(1+\|\bu\|_{L^s(Q)}\bigr).
		$$
		Combining this estimate with~\eqref{eq.est.p} and the growth
		condition in \Hyp{\Psi_{\mathrm{lb}}}, we obtain
		$$
		\|\bp_z^{t,x}\|_{L^{s'}(Q)}
		\leq C_\zeta C_\Psi\big(1+|\by_z^\bu(t,x)|^{n-1}\big)
		\leq C_1\bigl(1+\|\bu\|_{L^s(Q)}\bigr)^{n-1}(1+|z|)^{n-1},
		$$
		with $C_1:=C_\zeta C_\Psi(1+C_0^{n-1})$.
		
		\textit{(iii)}
		By the chain rule, for every $\bv\in L^s(Q)$,
		$$
		D_\bu\g(t,x,\bu,z)\cdot\bv
		=\Psi'_y\!\left(t,x,\by_z^\bu(t,x),z\right)\zeta_{b(\cdot,\cdot,z)\bv}(t,x)
		=\left\langle b(\cdot,\cdot,z)\,\bp_z^{t,x},\bv\right\rangle_{L^{s'},L^s},
		$$
		where the second equality follows from~\eqref{eq:def-transposition},
		applied with $F=b(\cdot,\cdot,z)\bv$ and the weight~\eqref{eq:weight-psi}.
		Since
		$\bu\mapsto\cG(\bu,z)(t,x)$ is affine and continuous and $\Psi'_y$ is
		continuous, $\bu\mapsto D_\bu\g(t,x,\bu,z)$ is continuous. The last
		assertion follows from $\bp_z^{t,x}=0$ if $t=0$ or $x\in\partial\cO$.
		
		\textit{(iv)}
		For every $F\in L^{s}(Q)$, the adjoint representation gives
		$$
		\left\langle D_\bu\g(t,x,\bu,z),F \right\rangle_{L^{s'},L^s}
		=\Psi'_y\!\left(t,x,\by_z^\bu(t,x),z\right)
		\zeta_{b(\cdot,\cdot,z)F}(t,x).
		$$
		The right-hand side is jointly continuous in $(t,x,\bu,z)$:
		the state map is continuous, $\Psi'_y$ is continuous,
		$z\mapsto b(\cdot,\cdot,z)F$ is continuous into $L^s(Q)$, and
		$F\mapsto\zeta_F$ is continuous into $C(\overline Q)$.  Let $B\subset L^s(Q)$ be bounded and $K\subset\R^m$ compact.
		By Proposition~\ref{prop:wellposed_Lip_u}, the states
		$\by_z^\bu$ are uniformly bounded in $C(\overline Q)$ for
		$(\bu,z)\in B\times K$. The growth condition on $\Psi'_y$,
		estimate~\eqref{eq.est.p}, and the boundedness of
		$z\mapsto b(\cdot,\cdot,z)$ on $K$ then yield
		$$
		\|D_\bu\g(t,x,\bu,z)\|_{L^{s'}(Q)}
		\leq
		\|b(\cdot,\cdot,z)\|_{L^\infty(Q)}
		\|\bp_z^{t,x}\|_{L^{s'}(Q)}
		\leq C_{B,K}.
		$$
		
		\textit{(v)}
		The mapping $(\bu,z)\mapsto\mathcal G(\bu,z)$ is continuously Fréchet
		differentiable, and the chain rule yields~\eqref{eq:DzPsi}. The continuity of
		$D_z\g$ follows from the continuity of the state map, of $\bu\mapsto X^\bu$, and of $\Psi'_y$ and $\Psi'_z$. 
		
		Finally, for fixed $(t,x,\bu)$, the mapping
		$z\longmapsto
		\bigl(\cG(\bu,z)(t,x),z\bigr)
		$ 
		is affine, and its composition with the convex function
		$(y,z)\mapsto\Psi(t,x,y,z)$ is therefore convex.
	\end{proof}
	
	\begin{remark}\label{rem:boundary-points}
		Points $(t,x)\in(\{0\}\times\overline{\mathcal{O}})
		\cup([0,T]\times\partial\mathcal{O})$ do not contribute to
		the sensitivity of $\g$ with respect to $\bu$, since
		the state is prescribed there and does not depend on
		$\bu$.
	\end{remark}
	\subsection{Aggregation principle for adjoint states}
	\label{sec:aggregation}
	Let $\varphi\in C(\overline Q)$ and let $M\subset\overline Q$ be nonempty
	and compact. For $\mu\in\cP(M)$, the linear form
	$F\mapsto\int_M\varphi\,\zeta_F\,d\mu$ is continuous on $L^s(Q)$
	by~\eqref{eq:est-zeta}; we denote by $\bp^\mu\in L^{s'}(Q)$ the function
	that represents it:
	\begin{equation}\label{eq:def-pmu}
		\la\bp^\mu,F\ra_{L^{s'},L^s}=\int_M\varphi(t,x)\,\zeta_F(t,x)\,d\mu(t,x)
		\qquad\forall\,F\in L^s(Q).
	\end{equation}
	By definition, $\bp^\mu$ is the transposition solution of
	\begin{equation}\label{eq:pz_measure}
		\begin{cases}
			-\partial_t\bp^\mu -\Delta\bp^\mu -a\,\bp^\mu
			=\varphi\,\mu\big|_Q,
			&\text{in }Q,\\[2pt]
			\bp^\mu=0,
			&\text{on }\Sigma_Q,\\[2pt]
			\bp^\mu(T,\cdot)
			=\varphi(T,\cdot)\,\mu\big|_{\{T\}\times\mathcal{O}},
			&\text{in }\mathcal{O},
		\end{cases}
	\end{equation}
	where $\mu|_Q$ and $\mu|_{\{T\}\times\mathcal{O}}$ denote the restrictions
	of $\mu$ to $Q$ and to $\{T\}\times\mathcal{O}$. The mass of $\mu$ on
	$(\{0\}\times\overline\cO)\cup([0,T]\times\partial\cO)$ does not enter,
	since $\zeta_F$ vanishes there. We call $\bp^\mu$ the \emph{aggregated
		adjoint state} associated with $\mu$.
	
	\begin{proposition}[Aggregation principle]
		\label{prop:convex_hull_M}
		Assume \Hyp{0}. Let $\varphi\in C(\overline Q)$, let $M\subset\overline Q$
		be nonempty and compact, and let $z\in\R^m$. Then
		\begin{equation}\label{eq:convex_hull_M}
			\overline{\operatorname{co}}\,\big\{b(\cdot,\cdot,z)\,\bp^{t,x}:\
			(t,x)\in M\big\}
			=\Big\{b(\cdot,\cdot,z)\,\bp^\mu:\ \mu\in\cP(M)\Big\},
		\end{equation}
		where $\bp^{t,x}$ is given by Proposition~\ref{prop:adjoint-existence}
		and the closure is taken in $L^{s'}(Q)$.
	\end{proposition}
	
	\begin{proof}
		Let $\cA_z$ denote the set $\{b(\cdot,\cdot,z)\bp^{t,x}:(t,x)\in M\}$.
		
		Let $\mu\in\cP(M)$. 
		The mapping $(t,x)\mapsto\bp^{t,x}$ is weakly continuous on the compact set $M$,
		hence strongly measurable (by Pettis' theorem) and norm bounded. Therefore,
		the Bochner integral $\int_M\bp^{t,x}\,d\mu(t,x)$ is well defined in
		$L^{s'}(Q)$, and, for every $F\in L^s(Q)$,
		$$
		\Big\la\int_M\bp^{t,x}\,d\mu(t,x),F\Big\ra_{L^{s'},L^s}
		=\int_M\la\bp^{t,x},F\ra_{L^{s'},L^s}\,d\mu(t,x)
		=\int_M\varphi(t,x)\,\zeta_F(t,x)\,d\mu(t,x).
		$$
		By~\eqref{eq:def-pmu}, $\bp^\mu=\int_M\bp^{t,x}\,d\mu(t,x)$. Moreover,
		$$
		b(\cdot,\cdot,z)\,\bp^\mu
		=\int_M b(\cdot,\cdot,z)\,\bp^{t,x}\,d\mu(t,x).
		$$
		If
		this element did not belong to $\overline{\operatorname{co}}\,\cA_z$, the
		Hahn--Banach theorem would give $F\in L^s(Q)$ with
		$\la b(\cdot,\cdot,z)\bp^\mu,F\ra>\sup_{\vartheta\in\cA_z}\la\vartheta,F\ra
		\ge\int_M\la b(\cdot,\cdot,z)\bp^{t,x},F\ra\,d\mu
		=\la b(\cdot,\cdot,z)\bp^\mu,F\ra$, a contradiction.
		
		Now, define
		$\cT_z:\cP(M)\longrightarrow L^{s'}(Q)$,  with  $\cT_z(\mu):=b(\cdot,\cdot,z)\bp^\mu$.
		For every $F\in L^s(Q)$,
		$$
		\left\langle \cT_z(\mu),F\right\rangle_{L^{s'},L^s}
		=\int_M \varphi(t,x)\,\zeta_{b(\cdot,\cdot,z)F}(t,x)\,d\mu(t,x).
		$$
		Since the integrand is continuous on $M$, the mapping $\cT_z$ is
		continuous from $\cP(M)$, endowed with the topology of weak
		convergence, into $L^{s'}(Q)$ endowed with
		its weak topology. Since $\cP(M)$ is compact and convex and
		$\cT_z$ is affine,  $\cT_z(\cP(M))$ is weakly compact and
		convex, hence closed. Moreover,
		$$ \cT_z(\delta_{(t,x)}) = b(\cdot,\cdot,z)\bp^{t,x}
		\qquad \forall\,(t,x)\in M.
		$$
		Thus $\cT_z(\cP(M))$ contains $\cA_z$, and therefore
		$\overline{\operatorname{co}}\, \cA_z$. 
	\end{proof}
	
	\section{Probust optimal control problem}
	\label{sec:probust-oc-problem}
	In this section, we study the probability function
	$$
	J(\bu)
	:=\PP\!\left[
	\max_{(t,x)\in\overline{Q}}
	\g(t,x,\bu,\xi)\le 0
	\right],
	\qquad\bu\in L^s(Q),
	$$
	and the problem $(\cPp)$; note that
	$\Jp(\bu)=J(\bu)-\int_Q\ell(t,x,\bu(t,x))\,dx\,dt$. We denote by $B(\bu,\veps)$ the open ball of
	$L^s(Q)$ with center $\bu$ and radius $\veps$.

	\subsection{Radial representation of the probability functional}
	
	We consider controls $\bu\in L^s(Q)$ satisfying 
	\begin{align*}
		\mbox{\Hyp{\mathrm{int}}}\hspace{0.3cm}
		& \max_{(t,x)\in\overline{Q}}
		\g(t,x,\bu,0)<0. \hspace{9cm}
	\end{align*}
	Since $\g$ is continuous
	(Proposition~\ref{prop:psi-properties}(i)) and $\overline Q$ is compact,
	if \Hyp{\mathrm{int}} holds at $\bu$, it holds on a neighbourhood of
	$\bu$ in $L^s(Q)$.
	
	Under \Hyp{\xi}, the random vector $\xi$ admits the representation
	$$
	\xi=\mathcal{R}\,L\,\Theta,
	$$
	where $L$ is the Cholesky factor of $\Sigma$ 
	(i.e., $\Sigma=LL^{\sf T}$), $\Theta$ is uniformly distributed on the unit 
	sphere $\mathbb{S}^{m-1}$ of $\R^m$, with uniform probability measure $\nu_{\mathbb S}$, and $\mathcal{R}$
	is a nonnegative real-valued random variable, independent of
	$\Theta$,
	with density
	\begin{equation}\label{density.fR}
		f_{\mathcal{R}}(r)
		:=\tilde{c}\,r^{m-1}\,\kg(r^2),
		\qquad r\ge 0,
	\end{equation}
	where $\tilde c>0$ is a normalizing constant and $\kg$ is the generator
	in Definition~\ref{def.EllipticDistribution}.
	We denote by $F_{\mathcal{R}}$ the cumulative distribution
	function of $\mathcal{R}$, with the convention
	$F_{\mathcal{R}}(+\infty):=1$. Since $\kg$ is continuous, $F_{\mathcal R}$ is continuously differentiable on $\R_+$, with
	derivative $f_{\mathcal R}$.

	For $(t,x)\in\overline{Q}$, $\bu\in L^s(Q)$ and
	$\ww\in\mathbb{S}^{m-1}$, we define the \emph{pointwise radius}
	$$
	\rho(t,x,\bu,\ww)
	:=\sup\left\{r\ge 0:\  \g(t,x,\bu,rL\ww)\le 0\right\},
	$$
	with $\sup\emptyset:=-\infty$, the function
	$$
	\Gamma(\bu,\ww,r):=\max_{(t,x)\in\overline{Q}}\g(t,x,\bu,rL\ww),
	\qquad r\ge0,
	$$
	and the \emph{radius}
	$$
	\rho(\bu,\ww)
	:=\sup\left\{r\ge 0:\ \Gamma(\bu,\ww,r)\le 0\right\}.
	$$
	Thus $\rho(\bu,\ww)$ is the largest $r$ such that the constraint holds on
	the whole cylinder $\overline{Q}$ for the parameter $rL\ww$. We set
	$$
	I(\bu):=\{\ww\in\mathbb S^{m-1}:\ \rho(\bu,\ww)<\infty\}
	\qquad\text{and}\qquad
	z_\ww:=\rho(\bu,\ww)\,L\ww,
	\quad\ww\in I(\bu).
	$$
	
	\begin{proposition}[Radial representation of $J$]
		\label{prop:radial-representation-J}
		Assume \Hyp{\mathrm{aff}}, \Hyp{\xi}, and \Hyp{\Psi}.
		Let $\bu\in L^s(Q)$ satisfy \Hyp{\mathrm{int}}.
		Then, for every
		$\ww\in\mathbb S^{m-1}$,
		\begin{equation}\label{eq:rho-inf}
			\rho(\bu,\ww)=\inf_{(t,x)\in\overline Q}\rho(t,x,\bu,\ww)>0,
			\qquad
			\Gamma(\bu,\ww,r)\le0\iff 0\le r\le\rho(\bu,\ww),
		\end{equation}
		the function $\ww\mapsto\rho(\bu,\ww)$ is lower semicontinuous, and
		\begin{equation}
			\label{eq:radial-representation-of-probability-function}
			J(\bu)
			=\int_{\mathbb{S}^{m-1}}
			F_{\mathcal{R}}\!\left(\rho(\bu,\ww)\right)
			\,d\nu_{\mathbb S}(\ww)
			=\int_{\mathbb{S}^{m-1}}
			\int_0^{\rho(\bu,\ww)} f_{\mathcal{R}}(r)\,dr
			\,d\nu_{\mathbb S}(\ww).
		\end{equation}
	\end{proposition}
	
	\begin{proof}
		Fix $\ww\in\mathbb S^{m-1}$. By Proposition~\ref{prop:psi-properties}(v),
		the functions $r\mapsto\g(t,x,\bu,rL\ww)$ are convex and continuous, and
		they are negative at $r=0$ by \Hyp{\mathrm{int}}. Hence
		$\{r\ge0:\g(t,x,\bu,rL\ww)\le0\}$ is the interval
		$[0,\rho(t,x,\bu,\ww)]$, or $\R_+$. The set $\{r\ge0:\Gamma(\bu,\ww,r)\le0\}$
		is the intersection of these intervals, which
		gives~\eqref{eq:rho-inf}; positivity follows from the continuity of
		$\Gamma(\bu,\ww,\cdot)$ at $0$. For $r>0$, convexity also gives
		$\rho(\bu,\ww)>r$ if and only if $\Gamma(\bu,\ww,r)<0$, and the latter
		condition defines an open subset of $\mathbb S^{m-1}$; hence
		$\rho(\bu,\cdot)$ is lower semicontinuous. Finally, since $\mathcal R$ and
		$\Theta$ are independent, conditioning on $\Theta$ and
		using~\eqref{eq:rho-inf} gives
		$$
		J(\bu)=\int_{\mathbb{S}^{m-1}}
		\PP\big[\Gamma(\bu,\ww,\mathcal R)\le0\big]\,d\nu_{\mathbb S}(\ww)
		=\int_{\mathbb{S}^{m-1}}
		\PP\big[\mathcal R\le\rho(\bu,\ww)\big]\,d\nu_{\mathbb S}(\ww),
		$$
		which is~\eqref{eq:radial-representation-of-probability-function}.
	\end{proof}
	
	\begin{remark}\label{rem:Hint-half}
		Assume \Hyp{\mathrm{aff}}, \Hyp{\xi} and \Hyp{\Psi}, and let
		$\bu\in L^s(Q)$ with $J(\bu)>1/2$. Then either \Hyp{\mathrm{int}} holds
		at $\bu$, or the function $z\mapsto\max_{(t,x)\in\overline Q}\g(t,x,\bu,z)$
		vanishes on a neighbourhood of $0$. Indeed, this function is convex by
		Proposition~\ref{prop:psi-properties}(v), so the set
		$C:=\{z\in\R^m:\max_{(t,x)\in\overline Q}\g(t,x,\bu,z)\le0\}$ is closed and
		convex. If $0\notin\operatorname{int}C$, there exists $w\in\R^m\setminus\{0\}$
		with $C\subset\{z:w^{\sf T}z\le0\}$, and the central symmetry of $\xi$
		gives $J(\bu)=\PP[\xi\in C]\le\PP[w^{\sf T}\xi\le0]=1/2$. Hence
		$0\in\operatorname{int}C$. If the maximum is $0$ at $z=0$, the convex
		function attains a local maximum at an interior point of $C$ and is
		therefore identically $0$ near $0$. In particular, \Hyp{\mathrm{int}}
		holds at every control with $J(\bu)>1/2$, except in this degenerate
		case.
	\end{remark}
	
	\subsection{Regularity properties and an abstract subdifferential formula}
	
	We use the following condition at a control $\bu\in L^s(Q)$, which
	relates the growth of $D_\bu\g$ with respect to $z$ to the tail of
	$f_{\mathcal{R}}$.
	\begin{align*}
		\mbox{\Hyp{\texttt{Growth}}}
		& \text{ \ There exist a non-decreasing function }
		\sigma:\R_+\to[1,\infty)\text{ and a constant }c>0\text{ such that}\\
		& \hspace{3mm}
		\lim_{r\to\infty} r^m\,\kg(r^2)\,\sigma(\mt r)=0
		\quad\forall\,\mt\ge 0,\\
		& \hspace{3mm}
		\left\|D_\bu\g(t,x,\bu',z)\right\|_{L^{s'}(Q)}
		\le c\,\sigma(|z|)
		\quad\forall\,\bu':\|\bu'-\bu\|_{L^s(Q)}\le c^{-1},
		\quad\forall\,z:|z|\ge c.
	\end{align*}
	
	Under \Hyp{\mathrm{aff}}, by~\eqref{eq:DuPsi_adjoint} and~\eqref{eq.est.p_G},
	\Hyp{\texttt{Growth}} holds at every $\bu\in L^s(Q)$ with $\sigma(r)=(1+r)^n$
	for any elliptical distribution whose generator  $\kg$ satisfies
	$r^{(m+n)/2}\kg(r)\to0$ as $r\to\infty$, for instance the Gaussian distribution.
	
	\begin{theorem}[Clarke subdifferential of $J$]
		\label{Th.Derv_J_1}
		Assume \Hyp{\mathrm{aff}}, \Hyp{\xi},  and \Hyp{\Psi}.
		Let $\bu\in L^s(Q)$ satisfy \Hyp{\mathrm{int}}
		and \Hyp{\texttt{Growth}}.
		Then $J$ is Lipschitz continuous on a neighbourhood of $\bu$, and
		\begin{equation}\label{eq:subd:clarke}
			\pclarke J(\bu)
			\subseteq
			\int_{I(\bu)}
			\Co\!\left\{
			-f_{\mathcal{R}}(\rho(\bu,\ww))\,
			\frac{D_\bu\g(t,x,\bu,\rho(\bu,\ww)L\ww)}
			{D_z\g(t,x,\bu,\rho(\bu,\ww)L\ww)^{\sf T}L\ww}
			:\ (t,x)\in Q^\rho(\bu,\ww)
			\right\}
			d\nu_{\mathbb S}(\ww),
		\end{equation}
		where for every $\ww\in I(\bu)$,
		$$
		Q^\rho(\bu,\ww)
		:=\left\{(t,x)\in\overline{Q}:\ \rho(\bu,\ww)=\rho(t,x,\bu,\ww)\right\}
		=\argmax_{(t,x)\in\overline Q}\g(t,x,\bu,z_\ww),
		$$
		is the  set of space--time points at which the radius is attained. 
	\end{theorem}
	
	\begin{proof}
		The proof follows the approach of~\cite{vanAckooij_Perez-Aros_2019}. For $\bv\in L^s(Q)$, we use the notation
		$\rho(\bv,\ww)$, $I(\bv)$ and $Q^\rho(\bv,\ww)$ with $\bv$ in place of $\bu$.
		
		\textit{Step 1: Continuity of the radial function.}
		By Proposition~\ref{prop:psi-properties}(i) and the compactness of
		$\overline Q$, $\Gamma$ is continuous on
		$L^s(Q)\times\mathbb S^{m-1}\times\R_+$, and $\Gamma(\bv,\ww,\cdot)$ is convex as a
		maximum of convex functions. The value $\Gamma(\bv,\ww,0)$ does not depend on
		$\ww$. By \Hyp{\mathrm{int}}, there exist $c_0>0$ and
		$\veps_1\in(0,c^{-1}]$, where $c$ is the constant in \Hyp{\texttt{Growth}}, such
		that $\Gamma(\bv,\ww,0)\le-c_0$ for every $\bv\in B(\bu,\veps_1)$ and every $\ww$.
		Let $\bv\in B(\bu,\veps_1)$. If $0\le r<r'$ and $\Gamma(\bv,\ww,r')\le0$, then
		$\Gamma(\bv,\ww,r)\le(1-r/r')\Gamma(\bv,\ww,0)+(r/r')\Gamma(\bv,\ww,r')<0$. Together
		with the continuity of $\Gamma$, this gives, for $r\ge0$,
		$$
		\Gamma(\bv,\ww,r)<0\iff r<\rho(\bv,\ww),
		\qquad
		\Gamma(\bv,\ww,\rho(\bv,\ww))=0\ \text{ if }\ww\in I(\bv).
		$$
		Consequently, for $r>0$, the sets $\{\rho>r\}=\{\Gamma(\cdot,\cdot,r)<0\}$ and
		$\{\rho<r\}=\bigcup_{0<r'<r}\{\Gamma(\cdot,\cdot,r')>0\}$ are open in
		$B(\bu,\veps_1)\times\mathbb S^{m-1}$, so that $\rho$ is continuous from
		$B(\bu,\veps_1)\times\mathbb S^{m-1}$ into $(0,+\infty]$. In the same way, for
		every $(t,x)$, the convex function $r\mapsto\g(t,x,\bv,rL\ww)$ is negative at
		$r=0$, so it has at most one zero in $\R_+$, equal to $\rho(t,x,\bv,\ww)$ when
		the latter is finite. Hence, for $\ww\in I(\bv)$,
		$$
		Q^\rho(\bv,\ww)=\{(t,x)\in\overline Q:\ \g(t,x,\bv,\rho(\bv,\ww)L\ww)=0\}
		=\argmax_{(t,x)\in\overline Q}\g(t,x,\bv,\rho(\bv,\ww)L\ww),
		$$
		which is nonempty and compact. Finally, by
		Proposition~\ref{prop:radial-representation-J},
		$J(\bv)=\int_{\mathbb S^{m-1}}j(\bv,\ww)\,d\nu_{\mathbb S}(\ww)$ with
		$j(\bv,\ww):=F_{\mathcal R}(\rho(\bv,\ww))$.
		
		The set
		$ I(\bv) =\left\{ \ww\in\mathbb S^{m-1}:
		\rho(\bv,\ww)<+\infty \right\} $
		is Borel measurable. In the remainder of the proof, we distinguish
		directions in $I(\bu)$, for which the threshold is finite, from
		directions in $\mathbb S^{m-1}\setminus I(\bu)$, for which
		$\rho(\bu,\ww)=+\infty$.
		
		\textit{Step 2: Non-vanishing of the denominator.}
		Let $\bv\in B(\bu,\veps_1)$, $\ww\in I(\bv)$, $(t,x)\in Q^\rho(\bv,\ww)$, and
		$\kappa(r):=\g(t,x,\bv,rL\ww)$. The function $\kappa$ is convex and continuously
		differentiable, $\kappa(0)\le-c_0$ and $\kappa(\rho(\bv,\ww))=0$. Hence
		\begin{equation}\label{eq:denominator}
			D_z\g(t,x,\bv,\rho(\bv,\ww)L\ww)^{\sf T}L\ww
			=\kappa'(\rho(\bv,\ww))
			\ge\frac{\kappa(\rho(\bv,\ww))-\kappa(0)}{\rho(\bv,\ww)}
			\ge\frac{c_0}{\rho(\bv,\ww)}>0 .
		\end{equation}
		This lower bound tends to $0$ as $\rho(\bv,\ww)\to\infty$.
		
		\textit{Step 3: Implicit differentiation.}
		Fix $\ww\in I(\bu)$, let $\bar\rho:=\rho(\bu,\ww)$ and
		$h(t,x,\bv,r):=\g(t,x,\bv,rL\ww)$. By Proposition~\ref{prop:psi-properties}(iv)--(v),
		$h$ is continuous, $h(t,x,\cdot,\cdot)$ is continuously differentiable,
		$$\partial_r h(t,x,\bv,r)=D_z\g(t,x,\bv,rL\ww)^{\sf T}L\ww$$ 
		is continuous in
		$(t,x,\bv,r)$, and $D_\bv h$ is weakly continuous in $(t,x,\bv,r)$.
		Moreover, Proposition~\ref{prop:psi-properties}(iv) yields
		$K_1>0$ such that
		$\|D_\bv h(t,x,\bv,r)\|_{L^{s'}(Q)}\leq K_1 $
		on
		$\overline Q\times B(\bu,\veps_1)\times[0,2\bar\rho]$.
		Formula~\eqref{eq:DzPsi} and the state estimates similarly yield
		$C_2>0$ such that $|\partial_r h(t,x,\bv,r)| \leq C_2 $
		on the same set. Let $\delta:=c_0/\bar\rho$.
		By~\eqref{eq:denominator}, $\partial_r h(t,x,\bu,\bar\rho)\ge\delta$ on
		$Q^\rho(\bu,\ww)$.
		
		We claim that there exist $\gamma>0$, $\beta\in(0,\bar\rho)$ and
		$\veps_2\in(0,\veps_1]$ such that $\partial_r h(t,x,\bv,r)\ge\delta/2$ for all
		$(t,x)\in W:=\{(t,x)\in\overline Q:\ h(t,x,\bu,\bar\rho)\ge-\gamma\}$,
		$\bv\in B(\bu,\veps_2)$ and $|r-\bar\rho|\le\beta$. Otherwise, there exist
		$(t_k,x_k)\in\overline Q$, $\bv_k\to\bu$ and $r_k\to\bar\rho$ such that
		$h(t_k,x_k,\bu,\bar\rho)\ge-1/k$ and $\partial_r h(t_k,x_k,\bv_k,r_k)<\delta/2$. A
		cluster point $(\bar t,\bar x)$ of $(t_k,x_k)$ satisfies
		$h(\bar t,\bar x,\bu,\bar\rho)\ge0$, hence $(\bar t,\bar x)\in Q^\rho(\bu,\ww)$ by
		Step~1, and $\partial_r h(\bar t,\bar x,\bu,\bar\rho)\le\delta/2$, a contradiction.
		Decreasing $\gamma$, we may assume that $\gamma\le\delta\beta/8$, and we set
		$\beta':=\min(\beta,\gamma/(2C_2))$.
		
		For $(t,x)\in W$, since $h(t,x,\bu,\bar\rho)\in[-\gamma,0]$, the mean value theorem
		gives $h(t,x,\bu,\bar\rho-\beta)\le-\delta\beta/2$ and
		$h(t,x,\bu,\bar\rho+\beta)\ge-\gamma+\delta\beta/2\ge3\delta\beta/8$. For
		$(t,x)\in\overline Q\setminus W$, we have $h(t,x,\bu,\bar\rho)<-\gamma$ and
		$h(t,x,\bu,0)\le-c_0$; by convexity and the bound on $\partial_rh$,
		$h(t,x,\bu,r)<-\gamma'$ for $r\in[0,\bar\rho+\beta']$, with
		$\gamma':=\min(c_0,\gamma/2)$. Since $h(t,x,\cdot,r)$ is $K_1$-Lipschitz
		continuous on $B(\bu,\veps_1)$ for $r\in[0,2\bar\rho]$, and since $\rho(\cdot,\ww)$
		is continuous (Step~1), there exists $\veps\in(0,\veps_2]$ such that, for every
		$\bv\in B(\bu,\veps)$:
		\begin{itemize}
			\item[(a)] $h(t,x,\bv,\bar\rho-\beta)<0<h(t,x,\bv,\bar\rho+\beta)$ for $(t,x)\in W$;
			\item[(b)] $h(t,x,\bv,r)<0$ for $(t,x)\in\overline Q\setminus W$ and
			$r\in[0,\bar\rho+\beta']$;
			\item[(c)] $\rho(\bv,\ww)<\bar\rho+\beta'$.
		\end{itemize}
		Let $\bv\in B(\bu,\veps)$ and $(t,x)\in W$. By (a) and since
		$\partial_r h(t,x,\bv,\cdot)\ge\delta/2$ on $[\bar\rho-\beta,\bar\rho+\beta]$, the function
		$h(t,x,\bv,\cdot)$ has a unique zero $\rho_{t,x}(\bv)$ in
		$(\bar\rho-\beta,\bar\rho+\beta)$, which is equal to $\rho(t,x,\bv,\ww)$ by Step~1.
		By the implicit function theorem, $\rho_{t,x}$ is continuously differentiable on
		$B(\bu,\veps)$, and
		\begin{equation}\label{eq:implicit-lambda}
			D\rho_{t,x}(\bv)
			=-\frac{D_\bu\g(t,x,\bv,\rho_{t,x}(\bv)L\ww)}
			{D_z\g(t,x,\bv,\rho_{t,x}(\bv)L\ww)^{\sf T}L\ww}.
		\end{equation}
		The map $(t,x,\bv)\mapsto\rho_{t,x}(\bv)$ is continuous on $W\times B(\bu,\veps)$,
		since every cluster point of $\rho_{t_k,x_k}(\bv_k)$, when
		$(t_k,x_k,\bv_k)\to(t,x,\bv)$, is a zero of $h(t,x,\bv,\cdot)$ in
		$[\bar\rho-\beta,\bar\rho+\beta]$. Hence $(t,x,\bv)\mapsto D\rho_{t,x}(\bv)$ is continuous
		for the weak topology of $L^{s'}(Q)$ and bounded by $2K_1/\delta$.
		
		We claim that
		\begin{equation}\label{eq:rho-min}
			\rho(\bv,\ww)=\min_{(t,x)\in W}\rho(t,x,\bv,\ww),\qquad \bv\in B(\bu,\veps).
		\end{equation}
		Let $r^*:=\rho(\bv,\ww)$, which is finite by (c). For $(t,x)\in W$,
		$\rho_{t,x}(\bv)=\rho(t,x,\bv,\ww)\ge r^*$. By Step~1, there exists $(t,x)$ such
		that $h(t,x,\bv,r^*)=0$; by (b) and (c), $(t,x)\in W$, hence $r^*=\rho_{t,x}(\bv)$.
		Moreover, $\{(t,x)\in W:\ \rho_{t,x}(\bu)=\bar\rho\}=Q^\rho(\bu,\ww)$.
		
		\textit{Step 4: Clarke subdifferential of the radius.}
		By~\eqref{eq:rho-min}, $-\rho(\cdot,\ww)=\max_{(t,x)\in W}(-\rho_{t,x})$ on
		$B(\bu,\veps)$, where $W$ is compact, the functions $-\rho_{t,x}$ are continuously
		differentiable and uniformly Lipschitz continuous, and their derivatives are
		weakly continuous in $(t,x,\bv)$. By \cite[Theorem~2.8.2 and its
		Corollary~2]{Clarke_1987}, $-\rho(\cdot,\ww)$ is Lipschitz continuous on $B(\bu,\veps)$, regular at $\bu$, and $\pclarke_\bu(-\rho)(\bu,\ww)=\Co\{-D\rho_{t,x}(\bu):\ (t,x)\in Q^\rho(\bu,\ww)\}$.
		Since $\pclarke(-F)=-\pclarke F$ \cite[Proposition~2.3.1]{Clarke_1987},
		\eqref{eq:implicit-lambda} gives
		\begin{equation}\label{eq:max-rule}
			\pclarke_\bu\rho(\bu,\ww)
			=\Co\!\left\{
			-\frac{D_\bu\g(t,x,\bu,\rho(\bu,\ww)L\ww)}
			{D_z\g(t,x,\bu,\rho(\bu,\ww)L\ww)^{\sf T}L\ww}
			:\ (t,x)\in Q^\rho(\bu,\ww)
			\right\}.
		\end{equation}
		Steps~3 and~4 apply at every $\bv\in B(\bu,\veps_1)$ and $\ww\in I(\bv)$, with
		$\bv$ in place of $\bu$.
		
		\textit{Step 5: Lipschitz continuity and conclusion.}
		Let $\theta:=\|L\|$. By \Hyp{\texttt{Growth}}, the boundedness in
		Proposition~\ref{prop:psi-properties}(iv), and the fact that
		$\sigma\geq1$, there exists $K_0>0$ such that
		$$
		\|D_\bu\g(t,x,\bv,z)\|_{L^{s'}(Q)}
		\leq
		K_0\,\sigma(|z|)
		$$
		for all $(t,x)\in\overline Q$, $\bv\in B(\bu,\veps_1)$, and
		$z\in\R^m$.
		
		Let $\bv\in B(\bu,\veps_1)$ and $\ww\in I(\bv)$, and write
		$\rho=\rho(\bv,\ww)$. Since $F_{\mathcal R}$ is continuously
		differentiable with derivative $f_{\mathcal R}$, the chain rule
		\cite[Theorem~2.3.9]{Clarke_1987}, together
		with~\eqref{eq:max-rule}, \eqref{eq:denominator}, and
		$|\rho L\ww|\leq\theta\rho$, shows that every
		$\vartheta\in\pclarke_\bu j(\bv,\ww)$ satisfies
		$$
		\|\vartheta\|_{L^{s'}(Q)}
		\leq
		f_{\mathcal R}(\rho)\,
		\frac{\rho}{c_0}\,
		K_0\,\sigma(\theta\rho)
		=
		\Lambda(\rho),
		$$
		where
		$$
		\Lambda(r)
		:=
		\frac{\tilde cK_0}{c_0}\,
		r^m\kg(r^2)\sigma(\theta r).
		$$
		By \Hyp{\texttt{Growth}} and the continuity of $\kg$, $\Lambda$ is
		bounded on $(0,+\infty)$, say by $K$, and
		$$
		\lim_{r\to+\infty}\Lambda(r)=0.
		$$
		
		Let $\bv,\bv'\in B(\bu,\veps_1)$, set
		$$
		\bv_\tau:=\bv+\tau(\bv'-\bv),
		\qquad
		\tau\in[0,1],
		$$
		and define
		$$
		I_\infty
		:=\left\{\tau\in[0,1]:\rho(\bv_\tau,\ww)=+\infty\right\}.
		$$
		The set $I_\infty$ is closed by Step~1, and $j(\bv_\tau,\ww)=1$ for
		$\tau\in I_\infty$. On every connected
		component of $[0,1]\setminus I_\infty$, the radius is finite, and Lebourg's
		mean value theorem \cite[Theorem~2.3.7]{Clarke_1987} yields
		$$|j(\bv_\tau,\ww)-j(\bv_{\tau'},\ww)|\le K\|\bv'-\bv\|_{L^s(Q)}|\tau-\tau'|.$$
		Since $\tau\mapsto j(\bv_\tau,\ww)$ is continuous on $[0,1]$ and constant
		on $I_\infty$, this same estimate holds for all $\tau,\tau'\in[0,1]$. Thus
		\begin{equation}
			\label{eq:j-Lip}
			|j(\bv,\ww)-j(\bv',\ww)|
			\leq
			K\,\|\bv-\bv'\|_{L^s(Q)}
			\qquad
			\forall\,\bv,\bv'\in B(\bu,\veps_1),\
			\forall\,\ww\in\mathbb S^{m-1}.
		\end{equation}
		
		We now consider a direction
		$$
		\ww\notin I(\bu),
		\qquad\text{so that}\qquad
		\rho(\bu,\ww)=+\infty.
		$$
		For $r>0$, define
		$$
		R_r(\ww)
		:=
		\inf_{\bv\in B(\bu,r)}
		\rho(\bv,\ww).
		$$
		The continuity of $\rho$ established in Step~1 implies
		$$
		R_r(\ww)\longrightarrow+\infty
		\qquad\text{as }r\downarrow0.
		$$
		Set $
		K_r(\ww):=\sup_{\lambda\geq R_r(\ww)}\Lambda(\lambda)$. 
		Since $\Lambda(\lambda)\to0$ as $\lambda\to+\infty$, we have
		$K_r(\ww)\longrightarrow0$ as $r\downarrow0$. 
		Repeating the preceding argument on line segments contained in
		$B(\bu,r)$ gives
		$$
		|j(\bv,\ww)-j(\bv',\ww)| \leq K_r(\ww)\,
		\|\bv-\bv'\|_{L^s(Q)} \qquad \forall\,\bv,\bv'\in B(\bu,r).
		$$
		It follows that $ j^\circ(\bu,\ww;\mathbf{h})=0$ for all 
		$\mathbf{h}\in L^s(Q)$ and therefore
		\begin{equation}
			\label{eq:infinite-radius-zero-subgradient}
			\pclarke_\bu j(\bu,\ww)=\{0\}
			\qquad
			\forall\,\ww\notin I(\bu).
		\end{equation}
		
		For every $\bv$, the mapping $\ww\mapsto j(\bv,\ww)$ is measurable
		by Step~1. The uniform estimate~\eqref{eq:j-Lip} allows us to apply
		\cite[Theorem~2.7.2]{Clarke_1987} to
		$$
		J(\bv)
		=
		\int_{\mathbb S^{m-1}}
		j(\bv,\ww)\,d\nu_{\mathbb S}(\ww).
		$$
		Thus, $J$ is Lipschitz continuous on $B(\bu,\veps_1)$ and
		$$
		\pclarke J(\bu)
		\subset
		\int_{\mathbb S^{m-1}}
		\pclarke_\bu j(\bu,\ww)\,d\nu_{\mathbb S}(\ww).
		$$
		By~\eqref{eq:infinite-radius-zero-subgradient}, the contribution of
		$\mathbb S^{m-1}\setminus I(\bu)$ is zero, so that
		$$
		\pclarke J(\bu)
		\subset
		\int_{I(\bu)}
		\pclarke_\bu j(\bu,\ww)\,d\nu_{\mathbb S}(\ww).
		$$
		For $\ww\in I(\bu)$, the chain rule gives
		$$
		\pclarke_\bu j(\bu,\ww)
		\subset
		f_{\mathcal R}(\rho(\bu,\ww))\,
		\pclarke_\bu\rho(\bu,\ww).
		$$
		Combining this inclusion with~\eqref{eq:max-rule}
		gives~\eqref{eq:subd:clarke}.
	\end{proof}
	
	
	\begin{cor}\label{Cor.Derv_J_1}
		Under the assumptions of Theorem~\ref{Th.Derv_J_1}, the following
		statements hold.
		\begin{itemize}
			\item[(i)] Equality holds in~\eqref{eq:subd:clarke}, and $-J$ is regular
			at $\bu$.
			\item[(ii)] If $Q^\rho(\bu,\ww)$ is a singleton for
			$\nu_{\mathbb S}$-a.e.\ $\ww\in I(\bu)$, then $\pclarke J(\bu)$ is a
			singleton and $J$ is strictly differentiable at $\bu$ (\(u\) in the sense of Clarke \cite{Clarke_1987}.
		\end{itemize}
	\end{cor}
	
	\begin{proof}
		(i) Let $\ww\in I(\bu)$. By Step~4 of the proof of Theorem~\ref{Th.Derv_J_1},
		$-\rho(\cdot,\ww)$ is regular at $\bu$ and~\eqref{eq:max-rule} holds. Near $\bu$,
		$-j(\cdot,\ww)$ is the composition of $-\rho(\cdot,\ww)$ with
		$\Re_- \ni \tau\mapsto-F_{\mathcal R}(-\tau)$, which is continuously differentiable and
		nondecreasing. By
		\cite[Theorem~2.3.9(i)]{Clarke_1987}, $-j(\cdot,\ww)$ is regular at $\bu$ and
		$\pclarke_\bu(-j)(\bu,\ww)=f_{\mathcal R}(\rho(\bu,\ww))\,\pclarke_\bu(-\rho)(\bu,\ww)$.
		Let $\ww\notin I(\bu)$. By Step~5 of the same proof, the Lipschitz constant of
		$j(\cdot,\ww)$ on $B(\bu,r)$ tends to $0$ as $r\to0$. Hence the directional
		derivative of $-j(\cdot,\ww)$ at $\bu$ exists and is equal to
		$(-j)^\circ(\bu,\ww;\bv)=0$ for every $\bv$, so that $-j(\cdot,\ww)$ is regular at
		$\bu$ and $\pclarke_\bu j(\bu,\ww)=\{0\}$.
		
		Since $-j(\cdot,\ww)$ is regular at $\bu$ for every $\ww$,
		\cite[Theorem~2.7.2]{Clarke_1987} shows that $-J$ is regular at $\bu$ and that
		$\pclarke(-J)(\bu)=\int_{\mathbb S^{m-1}}\pclarke_\bu(-j)(\bu,\ww)\,d\nu_{\mathbb S}(\ww)$.
		Using $\pclarke(-F)=-\pclarke F$ and~\eqref{eq:max-rule}, we obtain equality in~\eqref{eq:subd:clarke}.
		
		(ii) Under this assumption, the set under the integral
		in~\eqref{eq:subd:clarke} is a singleton for a.e.\ $\ww\in I(\bu)$, so
		that all its integrable selections coincide a.e.\ and the integral is a
		singleton. By (i), $\pclarke J(\bu)$ is a singleton. Since $J$ is
		Lipschitz continuous near $\bu$, $J$ is strictly differentiable at $\bu$
		\cite[Proposition~2.2.4]{Clarke_1987}.
	\end{proof}
	
	\subsection{Adjoint representation of the Clarke subdifferential}
	
	We now write the elements of $\pclarke J(\bu)$ with the adjoint states
	of Section~\ref{sec:state-and-adjoint}, using~\eqref{eq:DuPsi_adjoint}.
	For $\ww\in I(\bu)$, the denominator in~\eqref{eq:subd:clarke} is
	positive on $Q^\rho(\bu,\ww)$ by~\eqref{eq:denominator}, and
	by~\eqref{eq:DzPsi} it is equal to the denominator of the weight
	$\varphi_\ww$ in~\eqref{eq:weight-ww} below.
	
	\begin{theorem}[Adjoint representation of $\pclarke J(\bu)$]
		\label{Th.Deriv_J_adjoint}
		Assume \Hyp{\mathrm{aff}}, \Hyp{\xi}, and \Hyp{\Psi}. Let $\bu\in L^s(Q)$
		satisfy \Hyp{\mathrm{int}} and \Hyp{\texttt{Growth}}. Then, for every
		$\vartheta\in\pclarke J(\bu)$, there exists a measurable family of
		probability measures $\{\mu^\ww\}_{\ww\in I(\bu)}\subset\cP(\overline{Q})$
		such that, for $\nu_{\mathbb S}$-almost every $\ww\in I(\bu)$,
		$\supp(\mu^\ww)\subset Q^\rho(\bu,\ww)$, and
		\begin{equation}\label{eq:adjoint-repr-J}
			\vartheta
			=\int_{I(\bu)}
			-f_{\mathcal{R}}(\rho(\bu,\ww))\,
			b(\cdot,\cdot,\rho(\bu,\ww)L\ww)\,
			\bp_\ww
			\,d\nu_{\mathbb S}(\ww),
		\end{equation}
		where $\bp_\ww\in L^{s'}(Q)$ is the aggregated adjoint state
		associated with $\mu^\ww$, defined as the transposition solution
		of the backward parabolic equation
		\begin{equation}\label{eq:pz_measure_new}
			\begin{cases}
				-\partial_t\bp_\ww-\Delta\bp_\ww-a\,\bp_\ww
				=
				\varphi_\ww\,\mu^\ww\big|_Q,
				& \text{in }Q,
				\\[2mm]
				\bp_\ww=0,
				& \text{on }\Sigma_Q,
				\\[1mm]
				\bp_\ww(T,\cdot)
				=\varphi_\ww(T,\cdot)\,\mu^\ww\big|_{\{T\}\times\cO},
				& \text{in }\cO,
			\end{cases}
		\end{equation}
		with weight function
		\begin{equation}\label{eq:weight-ww}
			\varphi_\ww(t,x) := \frac{\Psi'_y(t,x,\by_\ww(t,x),z_\ww)}
			{\big(\Psi'_y(t,x,\by_\ww(t,x),z_\ww)\,X^\bu(t,x) + \Psi'_z(t,x,\by_\ww(t,x),z_\ww)\big)^{\sf T} L\ww},
			\qquad (t,x)\in Q^\rho(\bu,\ww),
		\end{equation}
		where $z_\ww = \rho(\bu,\ww)L\ww$, $\by_\ww := \cG(\bu,z_\ww)$, and $X^\bu$ is defined
		in~\eqref{X_u}.
	\end{theorem}
	\begin{proof}
		Let $\ww\in I(\bu)$ and $(t,x)\in Q^\rho(\bu,\ww)$. By~\eqref{eq:DzPsi},
		the denominator in~\eqref{eq:weight-ww} is equal to
		$D_z\g(t,x,\bu,z_\ww)^{\sf T}L\ww$, which is bounded from below by
		$c_0/\rho(\bu,\ww)>0$ by~\eqref{eq:denominator}. Hence
		$\varphi_\ww$ is continuous on the compact set
		$Q^\rho(\bu,\ww)$, and
		by~\eqref{eq:DuPsi_adjoint} and~\eqref{eq:weight-psi},
		$$
		\frac{D_\bu\g(t,x,\bu,z_\ww)}{D_z\g(t,x,\bu,z_\ww)^{\sf T}L\ww}
		= b(\cdot,\cdot,z_\ww)\,\bp^{t,x},
		$$
		where $\bp^{t,x}$ is the transposition solution of~\eqref{eq.adjoint_tx_varphi}
		with weight $\varphi_\ww$ (indeed, by~\eqref{eq:def-transposition}, dividing
		$\bp^{t,x}_{z_\ww}$ by the denominator amounts to replacing the weight
		$\Psi'_y(t,x,\by_\ww(t,x),z_\ww)$ by $\varphi_\ww(t,x)$).
		By Proposition~\ref{prop:convex_hull_M}, applied with $M=Q^\rho(\bu,\ww)$,
		$z=z_\ww$ and a continuous extension of $\varphi_\ww$ to $\overline Q$, the closed
		convex hull in~\eqref{eq:subd:clarke} is equal to
		$\{-f_{\mathcal R}(\rho(\bu,\ww))\,b(\cdot,\cdot,z_\ww)\,\bp^\mu_\ww:\ \mu\in\cP(Q^\rho(\bu,\ww))\}$,
		where $\bp^\mu_\ww$ is the solution of~\eqref{eq:pz_measure_new} with $\mu^\ww=\mu$.
		
		It remains to choose $\mu^\ww$ measurably. Let $\vartheta\in\pclarke J(\bu)$. By
		Theorem~\ref{Th.Derv_J_1}, $\vartheta=\int_{I(\bu)}\vartheta(\ww)\,d\nu_{\mathbb S}(\ww)$,
		where $\vartheta(\cdot)$ is Bochner integrable and, for a.e.\ $\ww\in I(\bu)$,
		$\vartheta(\ww)=-f_{\mathcal R}(\rho(\bu,\ww))\,b(\cdot,\cdot,z_\ww)\,\bp^\mu_\ww$ for some
		$\mu\in\cP(Q^\rho(\bu,\ww))$. For $(t,x)\in\overline Q$, let
		$$
		\tilde\varphi_\ww(t,x):=\frac{\Psi'_y(t,x,\by_\ww(t,x),z_\ww)}
		{\max\big(D_z\g(t,x,\bu,z_\ww)^{\sf T}L\ww,\ c_0/\rho(\bu,\ww)\big)},
		$$
		which is continuous and coincides with $\varphi_\ww$ on $Q^\rho(\bu,\ww)$
		by~\eqref{eq:denominator}. For $\mu\in\cP(\overline Q)$ and $w\in L^s(Q)$, set
		$$
		F_w(\ww,\mu):=-f_{\mathcal R}(\rho(\bu,\ww))\int_{\overline Q}
		\tilde\varphi_\ww\,\zeta_{b(\cdot,\cdot,z_\ww)w}\,d\mu,
		\qquad
		H(\ww,\mu):=\int_{\overline Q}\big|\g(t,x,\bu,z_\ww)\big|\,d\mu(t,x).
		$$
		These functions are measurable in $\ww$ and continuous in $\mu$ for
		the topology of weak convergence of probability measures. Hence, they are
		jointly measurable on $I(\bu)\times\cP(\overline Q)$. By Step~1 of the
		proof of Theorem~\ref{Th.Derv_J_1},
		$$
		\max_{(t,x)\in\overline Q}\g(t,x,\bu,z_\ww)=0,
		\qquad
		Q^\rho(\bu,\ww)
		=\{(t,x)\in\overline Q:\g(t,x,\bu,z_\ww)=0\}.
		$$
		Therefore, $\mu\in\cP(Q^\rho(\bu,\ww))$ if and only if
		$H(\ww,\mu)=0$, and in this case 
		$$F_w(\ww,\mu)=\langle-f_{\mathcal R}(\rho(\bu,\ww))\,b(\cdot,\cdot,z_\ww)\,\bp^\mu_\ww,w\rangle.$$
		
		Let $(w_j)_{j\in\N}$ be dense in $L^s(Q)$ and define
		$$
		\mathcal K(\ww)
		:=
		\left\{
		\mu\in\cP(\overline Q):
		H(\ww,\mu)=0,\quad
		F_{w_j}(\ww,\mu)
		=
		\la\vartheta(\ww),w_j\ra_{L^{s'},L^s}
		\ \text{for every }j\in\N
		\right\}.
		$$
		For $\nu_{\mathbb S}$-a.e. $\ww\in I(\bu)$, the set
		$\mathcal K(\ww)$ is nonempty. It is closed in
		$\cP(\overline Q)$ and hence compact. Moreover, its graph is
		measurable, since $H$ and the functions $F_{w_j}$ are jointly
		measurable. The measurable selection theorem
		\cite[Theorem~III.22]{CastaingValadier1977} therefore yields a
		measurable selection
		$$
		\ww\longmapsto\mu^\ww\in\mathcal K(\ww)
		$$
		on a subset of full $\nu_{\mathbb S}$-measure in $I(\bu)$; it may be extended
		arbitrarily on the remaining null set.
		
		By the definition of $H$,
		$$
		\supp(\mu^\ww)\subset Q^\rho(\bu,\ww)
		$$
		for $\nu_{\mathbb S}$-a.e. $\ww\in I(\bu)$. The identities involving
		$F_{w_j}$, together with the density of $(w_j)_{j\in\N}$ in
		$L^s(Q)$, imply
		$$
		\vartheta(\ww)
		=
		-f_{\mathcal R}(\rho(\bu,\ww))\,
		b(\cdot,\cdot,z_\ww)\,\bp_\ww
		$$
		in $L^{s'}(Q)$ for $\nu_{\mathbb S}$-a.e. $\ww\in I(\bu)$.
		Integration over $I(\bu)$ gives~\eqref{eq:adjoint-repr-J}.
	\end{proof}

	\subsection{Necessary optimality conditions}
	\label{sec:optimality-conditions}
	
	We now derive first-order necessary optimality conditions for $(\cPp)$.
	
	\begin{theorem}[Pontryagin-type necessary optimality condition]
		\label{thm:probust-optimality}
		Assume \Hyp{\mathrm{aff}}, \Hyp{\xi}, \Hyp{\Psi},  and \Hyp{\ell}.
		Let $\bar\bu\in\cU$ be a local maximizer of $(\cPp)$, and assume \Hyp{\mathrm{int}} and \Hyp{\texttt{Growth}} at $\bar\bu$.
		Then there exists a measurable family of probability measures
		$$
		\{\mu^\ww\}_{\ww\in I(\bar\bu)}\subset\cP(\overline{Q})
		$$
		such that, for $\nu_{\mathbb S}$-almost every $\ww\in I(\bar\bu)$,
		$$
		\supp(\mu^\ww)\subset Q^\rho(\bar\bu,\ww),
		$$
		and the associated aggregated adjoint states $\bp_\ww$,
		solutions of~\eqref{eq:pz_measure_new}--\eqref{eq:weight-ww}
		with $\bu=\bar\bu$, satisfy the Pontryagin condition
		\begin{equation}\label{eq:pontryagin}
			\int_{I(\bar\bu)}
			f_{\mathcal{R}}(\rho(\bar\bu,\ww))\,
			b(\cdot,\cdot,\rho(\bar\bu,\ww)L\ww)\,
			\bp_\ww
			\,d\nu_{\mathbb S}(\ww)
			+\ell'_u(\cdot,\cdot,\bar\bu)
			\in - N_{\cU}(\bar\bu),
		\end{equation}
		or equivalently
		$$
		\left\la
		\int_{I(\bar\bu)}
		f_{\mathcal{R}}(\rho(\bar\bu,\ww))\,
		b(\cdot,\cdot,\rho(\bar\bu,\ww)L\ww)\,
		\bp_\ww
		\,d\nu_{\mathbb S}(\ww)
		+\ell'_u(\cdot,\cdot,\bar\bu),
		\bu-\bar\bu
		\right\ra_{L^{s'},L^s}
		\geq 0
		\qquad\forall\,\bu\in\cU.
		$$
	\end{theorem}
	
	\begin{proof}
		By Theorem~\ref{Th.Derv_J_1}, $\Jp$ is Lipschitz continuous near $\bar\bu$,
		and $\bar\bu$ is a local minimizer of $-\Jp$ on the closed convex set $\cU$. Hence
		$0\in\pclarke(-\Jp)(\bar\bu)+N_\cU(\bar\bu)$, see \cite[Corollary of
		Proposition~2.4.3]{Clarke_1987}. Since the integral term is continuously
		differentiable with derivative $\ell'_u(\cdot,\cdot,\bar\bu)$,
		$\pclarke(-\Jp)(\bar\bu)=-\pclarke J(\bar\bu)+\ell'_u(\cdot,\cdot,\bar\bu)$
		\cite[Proposition~2.3.1 and Corollary~1 of Proposition~2.3.3]{Clarke_1987}.
		Thus there exists $\vartheta\in\pclarke J(\bar\bu)$ such that
		$\vartheta-\ell'_u(\cdot,\cdot,\bar\bu)\in N_\cU(\bar\bu)$, and
		Theorem~\ref{Th.Deriv_J_adjoint} gives~\eqref{eq:pontryagin}.
	\end{proof}
	
	\begin{remark}
		When $\cU=L^s(Q)$ (unconstrained case, $U=\R$), the normal
		cone $N_{\cU}(\bar\bu)=\{0\}$ and condition~\eqref{eq:pontryagin}
		reduces to the stationarity condition
		$$
		\int_{I(\bar\bu)}
		f_{\mathcal{R}}(\rho(\bar\bu,\ww))\,
		b(\cdot,\cdot,\rho(\bar\bu,\ww)L\ww)\,
		\bp_\ww
		\,d\nu_{\mathbb S}(\ww)
		= -\ell'_u(\cdot,\cdot,\bar\bu)
		\quad\text{in }L^{s'}(Q).
		$$
	\end{remark}
	
	\begin{remark}\label{rmq:non_conv}
		Under \Hyp{\mathrm{aff}} and \Hyp{\Psi}, the mapping
		$  \bu \longmapsto\psi(t,x,\bu,z) $
		is convex for every fixed $(t,x,z)$. Moreover, for every fixed
		$(t,x,\bu)$, the mapping
		$  z\longmapsto\psi(t,x,\bu,z) $ is convex. 
		These properties are used in the spherical--radial
		representation and in the derivation of the subdifferential formula.
		
		They do not imply, however, that the probability functional
		$ J(\bu) =
		\mathbb P\left[ \max_{(t,x)\in\overline Q}
		\psi(t,x,\bu,\xi)    \leq 0  \right]$ 
		is concave with respect to $\bu$. Consequently, even if one additionally assumes that $\ell(t,x,\cdot)$ is convex, the objective
		$\Jp$ is not concave in general. The optimality condition in
		Theorem~\ref{thm:probust-optimality} is therefore only necessary.
		Under additional assumptions on the distribution, concavity
		properties of probability functions may hold on regions corresponding
		to sufficiently high probability levels. 
	\end{remark}
	
	\section{Lookback control problem}
	\label{sec:lookback}
	In this section, we focus on the lookback problem $(\cPr)$.
	We recall the notation $\g(t,x,\bu,z) = \Psi(t,x,\cG(\bu,z)(t,x),z)$ and define
	$$
	\Phi(\bu):= \max_{(t,x,z) \in \overline{Q}\times \frk{Z}} \g(t,x,\bu,z),
	$$
	so that $\Jr(\bu)=\Phi(\bu)+\int_Q \ell(t,x,\bu(t,x))\,dx\,dt$.
	Here $\frk Z$ is compact and nonempty. Neither \Hyp{\mathrm{aff}} nor \Hyp{\xi}
	is needed in this section.
	\subsection{Clarke subdifferential of the lookback functional}
	Define the active set
	$$
	M(\bu) = \argmax_{(t,x,z) \in \overline{Q}\times\frk{Z}} \g(t,x,\bu,z).
	$$
	It is nonempty and compact by continuity of
	$(t,x,z)\mapsto\g(t,x,\bu,z)$.
	
	\begin{lem}
		\label{lem:clarke-subdifferential}
		Assume \Hyp{0} and \Hyp{\Psi_{\mathrm{lb}}}, and let $\frk Z$ be a
		compact subset of $\R^m$. Then $\Phi$ is finite and locally Lipschitz
		continuous on $L^s(Q)$. Moreover, for every $\bu\in L^s(Q)$,
		$$
		\pclarke \Phi(\bu) =\left\lbrace \int_{\overline{Q}\times\frk{Z}} b(\cdot,\cdot,z) \bp_z^{t,x} \,d\nu(t,x,z) \mid \nu \in \mathcal{P}(M(\bu))\right\rbrace \subset L^{s'}(Q),
		$$
		where $\bp_z^{t,x}\in L^{s'}(Q)$ is the transposition solution
		of~\eqref{eq.adjoint_tx_varphi} with weight
		$\varphi(t,x)=\Psi'_y(t,x,\by^\bu_z(t,x),z)$.
		Equivalently, $\pclarke\Phi(\bu)$ is the closed convex hull of the
		gradients associated with the active indices:
		$$
		\pclarke\Phi(\bu)
		=\Co\!\left\{
		b(\cdot,\cdot,z)\,\bp_z^{t,x}:(t,x,z)\in M(\bu)
		\right\}.
		$$
	\end{lem}
	\begin{proof}
		By Proposition~\ref{prop:psi-properties}(i) and the compactness of
		$\overline Q\times\frk Z$, the function $\Phi$ is finite. Moreover,
		for every $(t,x,z)\in\overline Q\times\frk Z$, the mapping
		$\bu\mapsto\g(t,x,\bu,z)$ is continuously Fréchet differentiable,
		with derivative given by~\eqref{eq:DuPsi_adjoint}. By
		Proposition~\ref{prop:psi-properties}(iv), these derivatives are
		weakly continuous with respect to $(t,x,\bu,z)$ and bounded on bounded
		sets. The maximum rule
		\cite[Theorem~2.8.2 and Corollary~2]{Clarke_1987} therefore yields the
		local Lipschitz continuity of $\Phi$ and
		$$
		\pclarke\Phi(\bu)
		=
		\overline{\operatorname{co}}
		\left\{
		b(\cdot,\cdot,z)\,\bp_z^{t,x}
		:
		(t,x,z)\in M(\bu)
		\right\}.
		$$
		The representation by probability measures follows as in the proof of
		Proposition~\ref{prop:convex_hull_M}, since
		$$
		(t,x,z)\longmapsto
		b(\cdot,\cdot,z)\,\bp_z^{t,x}
		$$
		is weakly continuous on the compact set $M(\bu)$.
	\end{proof}
	
	For $z\in\R^m$, define the compact set
	\begin{equation}
		\label{eq:Mzu-definition}
		M_z(\bu):=\argmax_{(t,x)\in\overline Q}\Psi\big(t,x,\cG(\bu,z)(t,x),z\big).
	\end{equation}
	Let $\pi:\overline Q\times\frk Z\to\frk Z$ be the canonical
	projection and $\pi_\#\nu$ the push-forward of $\nu$ by $\pi$.
	
	\begin{theorem}
		\label{thm:subdifferential-lookback-measure-adjoint-form}
		Suppose the assumptions of Lemma~\ref{lem:clarke-subdifferential} are satisfied. 
		Let $\vartheta \in \pclarke \Phi(\bu)$ and let $\nu \in \mathcal{P}(M(\bu))$ be such that
		$\vartheta=
		\int_{\overline Q\times\frk Z}
		b(\cdot,\cdot,z)\bp_z^{t,x}\,d\nu(t,x,z)$.
		Set 
		$\tilde{\mu} :=\pi_{\#}\nu$.
		Then, there exists a $\tilde{\mu}$-a.e.~uniquely defined Borel family of probability measures $ \nu_z \in \mathcal{P}(M_z(\bu))$, 
		for $\tilde\mu$-a.e. $z \in \pi(M(\bu))$, such that
		\begin{equation}
			\label{eq:disintegrated-measure}
			\vartheta = \int_{\frk{Z}} b(\cdot,\cdot,z)\bp_z^{\nu_z} \,d\tilde{\mu}(z) \quad \text{in } L^{s'}(Q),
		\end{equation}
		where the adjoint state $\bp_z^{\nu_z}$ is the transposition solution of the backward parabolic equation
		\begin{equation}\label{eq:pz_measure_lookback} 
			\begin{cases} -\partial_t \bp_z^{\nu_z} - \Delta \bp_z^{\nu_z} - a\bp_z^{\nu_z} =\Psi'_y(\cdot,\cdot,\by_z^{\bu},z)\,{\nu_z}_{\mid Q} & \text{in } Q,\\[1mm] 
				\bp_z^{\nu_z} = 0 & \text{on } \Sigma_Q,\\[1mm] \bp_z^{\nu_z}(T,\cdot) = \Psi'_y(T,\cdot,\by_z^{\bu}(T,\cdot),z)\,{\nu_z}_{\mid\{T\}\times\cO}, & \text{in }\cO, \end{cases} \end{equation}
		and $\by^\bu_z=\cG(\bu,z)$ is the solution to~\eqref{eq.State}.
	\end{theorem}
	
	\begin{proof}
		Let $\vartheta \in \pclarke \Phi(\bu)$. From Lemma~\ref{lem:clarke-subdifferential}, there exists
		$\nu \in \mathcal{P}(M(\bu))$ such that 
		\[
		\vartheta = \int_{\overline{Q}\times\frk{Z}} b(\cdot,\cdot,z) \bp_z^{t,x} \, d\nu(t,x,z) \in L^{s'}(Q).
		\]
		
		Define the function $\Xi \colon \overline{Q} \times\frk{Z} \rightarrow L^{s'}(Q)$ by
		\[
		\Xi(t,x,z) := b(\cdot,\cdot,z) \bp_z^{t,x}(\cdot,\cdot).
		\]
		By Proposition~\ref{prop:psi-properties}(iv), $\Xi$ is weakly continuous on
		$\overline{Q}\times\frk{Z}$, hence weakly measurable.
		Since $L^{s'}(Q)$ is separable, Pettis' theorem yields that
		$\Xi$ is strongly measurable
		(see~\cite[Proposition~3.7]{Brezis2011}).
		By Proposition~\ref{prop:psi-properties}(iv), $\Xi$ is also bounded on
		$\overline Q\times\frk Z$. Therefore
		$$
		\int_{\overline Q\times \frk Z}\|\Xi(t,x,z)\|_{L^{s'}(Q)}\,d\nu(t,x,z)<\infty,
		$$
		and hence $\Xi$ is $\nu$-Bochner integrable in $L^{s'}(Q)$.
		We identify $\pi^{-1}(z)$ with $\overline{Q}$ and set $\tilde{\mu}:=\pi_{\#} \nu \in \mathcal{P}(\frk{Z})$. From the disintegration theorem 
		(cf.~\cite[Theorem 5.3.1]{Ambrosio2005}), there exists a family of probability measures $\{\nu_z\}_{z \in \frk{Z}} \subset \mathcal{P}(\overline{Q})$ such that \[\int_{\overline{Q} \times \frk{Z}} \chi(t,x,z) \, d\nu(t,x,z) = \int_{\frk{Z}}  \int_{\overline{Q}} \chi(t,x,z) \, d \nu_z (t,x) \, d\tilde{\mu}(z)\] for arbitrary Borel maps $\chi \colon \overline{Q} \times \frk{Z} \rightarrow [0,+\infty]$. With $\chi(t,x,z):=\lVert \Xi(t,x,z)\rVert_{L^{s'}(Q)}$, we see that 
		\[h(z):=\int_{\overline{Q}} \Xi(t,x,z)\, d \nu_z(t,x)\] 
		is a well-defined Bochner integral and $h \in L_{\tilde{\mu}}^1(\frk{Z};L^{s'}(Q))$.
		
		Now, consider an arbitrary element $\bv \in L^{s}(Q)$ and denote by $\langle \cdot, \cdot \rangle$ the canonical pairing of $L^{s'}(Q)$ with $L^s(Q)$. We can apply the disintegration theorem to the map $\chi(t,x,z)=\langle \Xi(t,x,z),\bv\rangle$ (being Bochner integrable, this mapping can be decomposed into its positive and negative parts so that the images are in $[0,\infty)$, as required).
		
		Since Bochner integration commutes with linear maps, we have for any $\bv \in L^s(Q)$ that
		\begin{align*}
			\Big\langle \int_{\overline{Q}\times\frk{Z}}  \Xi(t,x,z)\, d\nu(t,x,z) , \bv \Big\rangle &=\int_{\overline{Q}\times\frk{Z}}  \langle \Xi(t,x,z),\bv \rangle\, d\nu(t,x,z) \\
			&=\int_{\frk{Z}} \int_{\overline{Q}} \langle \Xi(t,x,z),\bv\rangle \, d\nu_z(t,x) \, d\tilde{\mu}(z)  = \Big\langle \int_{\frk{Z}} h(z)\, d\tilde{\mu}(z), \bv\Big\rangle.
		\end{align*}
		It follows from the Hahn--Banach theorem that 
		\begin{equation}
			\label{eq:disintegration-theorem-Bochner-integral}
			\int_{\overline{Q}\times\frk{Z}}  \Xi(t,x,z)\, d\nu(t,x,z) = \int_{\frk{Z}} \int_{\overline{Q}} \Xi(t,x,z)\, d \nu_z(t,x) \, d \tilde{\mu}(z).
		\end{equation}
		
		Recall that $\nu = \int_{\frk{Z}} \nu_z \, d \tilde{\mu}(z)$ is supported on $M(\bu)$. Hence, for $\tilde\mu$-a.e. \[z \in \pi(M(\bu)) = \{ \,z \in \frk{Z} : \, (t,x,z) \in M(\bu)\, \},\] the measure $\nu_z$ is supported on the (nonempty) set $M_z(\bu)$, so that the aggregated adjoint state 
		\[
		b(\cdot,\cdot,z)\bp_z^{\nu_z} = \int_{M_{z}(\bu)} b(\cdot,\cdot,z)\bp_z^{t,x} \, d\nu_z(t,x)
		\]
		can be defined with $\bp_z^{\nu_z}$ being the solution to \eqref{eq:pz_measure} with $\mu = \nu_z$ and $\varphi(t,x)=\Psi_y'(t,x,\by_z^{\bu}(t,x),z)$. With $\Xi(t,x,z) = b(\cdot,\cdot,z)\bp_z^{t,x}$ and \eqref{eq:disintegration-theorem-Bochner-integral}, we have \eqref{eq:disintegrated-measure}.
	\end{proof}
	
	\subsection{Optimality conditions}
	By Lemma~\ref{lem:clarke-subdifferential} and \Hyp{\ell},
	$\Jr$ is locally Lipschitz continuous. Hence, if
	$\bar\bu\in\cU$ is a local solution, the Clarke necessary optimality
	condition gives
	$$ 0 \in \pclarke\Phi(\bar\bu) + \ell'_u(\cdot,\cdot,\bar\bu) +
	N_{\cU}(\bar\bu). $$
	Applying Lemma~\ref{lem:clarke-subdifferential} and
	Theorem~\ref{thm:subdifferential-lookback-measure-adjoint-form} yields the following adjoint formulation.
	
	\begin{theorem}[Necessary optimality conditions for the lookback problem]
		\label{thm:lookback-optimality}
		Assume that \Hyp{0}, \Hyp{\Psi_{\mathrm{lb}}}, and \Hyp{\ell} hold,
		and let $\frk Z\subset\R^m$ be compact.
		If $\bar\bu\in\cU$ is a local solution of $(\cPr)$, then
		there exist a probability measure $\tilde\mu$ supported on
		$\pi(M(\bar\bu))$ and a Borel family
		$$
		\nu_z\in\cP(M_z(\bar\bu)) \qquad
		\text{for $\tilde\mu$-a.e. }z\in\pi(M(\bar\bu)),
		$$
		such that
		\begin{equation}
			\label{eq:lookback-OC}
			\left\la
			\int_{\frk Z}
			b(\cdot,\cdot,z)\,\bar\bp_z^{\nu_z}\,d\tilde\mu(z)
			+\ell'_u(\cdot,\cdot,\bar\bu),
			\bv-\bar\bu
			\right\ra_{L^{s'}(Q),L^s(Q)}
			\geq 0
			\qquad
			\forall\,\bv\in\cU.
		\end{equation}
		Here, $\bar\bp_z^{\nu_z}$ is the transposition solution
		of~\eqref{eq:pz_measure_lookback} associated with the control
		$\bar\bu$ and the state $\bar\by_z=\cG(\bar\bu,z)$.
	\end{theorem}

	\begin{remark}
		Assume in addition that, for every
		$(t,x,z)\in\overline Q\times\frk Z$, the mapping
		$$
		y\longmapsto\Psi(t,x,y,z)
		$$
		is convex and that, for a.e. $(t,x)\in Q$, the mapping
		$$
		u\longmapsto \ell(t,x,u)
		$$
		is convex. Then $\Phi$ and $\Jr$ are convex. Moreover,
		$$
		\pclarke\Phi(\bu)=\partial\Phi(\bu),
		$$
		where $\partial\Phi$ denotes the subdifferential of convex analysis.
		Consequently, condition~\eqref{eq:lookback-OC} is
		also sufficient for global optimality.
	\end{remark}
	
	\begin{remark}[Comparison with the probust problem]
		The optimality conditions for the lookback and probust problems have
		a similar adjoint structure. In the lookback problem, the adjoint
		state $\bar\bp_z^{\nu_z}$ is driven by a measure $\nu_z$ supported on
		the active set $M_z(\bar\bu)$, for $\tilde\mu$-a.e.
		$z\in\pi(M(\bar\bu))$. In the probust problem, the adjoint state
		$\bp_\ww$ is driven by a measure supported on
		$Q^\rho(\bar\bu,\ww)$ and is weighted by
		$ f_{\mathcal R}\bigl(\rho(\bar\bu,\ww)\bigr)$
		before integration over the active directions
		$\ww\in I(\bar\bu)$.
		
		Under the assumptions of Theorem~\ref{thm:lookback-optimality}, both
		sets of conditions are necessary only. Under the additional convexity
		assumptions of the preceding remark, the lookback condition is also
		sufficient, whereas the probust problem remains nonconvex in general.
		
		Finally, the lookback analysis requires neither the affine structure \Hyp{\mathrm{aff}} nor the distributional assumption \Hyp{\xi}; these assumptions are specific to the radial decomposition used for the probust problem.
	\end{remark}

	\section{Numerical simulations}\label{sec:numerics}
	In this section, we apply the theoretical results from the previous sections to a practical example. We consider a one-dimensional spatial domain $\cO=(-3,3)$ and choose $T=5$. Since $s>N/2+1$, the control space may be chosen as $L^2(Q)$. 
	
	The state and adjoint equations are
	discretized on a uniform grid with $60$ time steps and
	$60$ spatial intervals. The notations $\overline Q_h$, $\mathcal U_h$, and $\mathcal G_h$ stand for the
	discretizations of $\overline Q$, $\mathcal U$, and $\mathcal G$. We use centered finite differences in
	space and backward Euler in time. After the change of variables $\widetilde t=T-t$, the adjoint equations are solved with the same
	scheme.
	
	\subsection{Approximation of the subdifferential of the probability function}
	We describe how to approximate an element of the subdifferential from Theorem~\ref{Th.Deriv_J_adjoint}. In the case when the term $b$ appearing in front of the control does not depend on $z$, that is, $b_i\equiv0$ for $i=1,\dots,m$, the solutions $X_i:=X^\bu_i$ of~\eqref{eq.Lin-state_z} do not depend on $\bu$, and
	\begin{equation}
		\label{eq:easy-state-without-b-depending-on-z}
		\cG(\bu,z) = \cG(\bu,0) +\sum_{i=1}^m z_i\,X_i,
	\end{equation}
	where the \textit{mean state} $\cG(\bu,0)$ is the solution to \eqref{eq.State} with $z=0$. The functions $X_1,\dots,X_m$ can be determined once, so that the evaluation of $\mathcal{G}(\bm{u},rL\eta)$ involves solving only one PDE, namely, for $\mathcal{G}(\bu,0)$. This structure simplifies the computation of the radius $\rho(\bu,\eta)$ considerably. 
	
	The steps to approximate the subgradient are shown in Algorithm~\ref{alg:subgrad-estimate}. The input is a discretized control $\bu_h^k$ at the $k$th iterate of the corresponding optimization method. To solve the adjoint equation given a control $\bu_h^k$ and a sample $\eta$, one must construct a probability measure $\mu_h^{\eta,k}$ supported on the set  $Q_h^\rho(\bu_h^k,\ww)=\{(t,x)\in \overline{Q}_h\, :\, \Psi(t,x,\cG_h(\bu_h^k,z_\eta)(t,x),z_\eta)=0\}$, where $z_\eta:=\rho(\bu_h^k,\ww)L\ww$. 
	One possibility is to compute the average of Dirac measures, i.e., with the number $M_h^{\eta,k}:=|Q_h^{\rho}(\bu_h^k,\eta)|$ of elements in the set $Q_h^{\rho}(\bu_h^k,\eta)$, we set
	\begin{equation}
		\label{eq:discretized-measure}
		\mu_h^{\eta,k} = \frac{1}{M_h^{\eta,k}}\sum_{i=1}^{M_h^{\eta,k}} \delta_{(t_i,x_i)}, \quad (t_i,x_i) \in Q_h^{\rho}(\bu_h^k,\eta).
	\end{equation}
	This choice will be compared to a randomized approach in the numerical experiments. 
	\FloatBarrier 
	\begin{algorithm}[ht]
		\caption{Computation of discretized subgradient of probability function}
		\label{alg:subgrad-estimate}
		\begin{algorithmic}[]
			\State \textbf{Input:} A given discretized control $\bu_h^k \in \mathcal{U}_h$.
			\State \textbf{Initialize:} Subgradient $\vartheta_h^k:=0$.
			\State Compute the solution $\cG_h(\bu_h^k,0)$ of \eqref{eq.State}.
			\If{$\max_{(t,x) \in \overline{Q}} \Psi\!\big(t,x,\cG_h(\bu_h^k,0)(t,x),0\big) \geq 0$} 
			\State Stop; no subgradient available.
			\EndIf
			\State Compute the weak solutions $X^k_h :=(X^{\bu_h^k}_{1,h}, \cdots, X^{\bu_h^k}_{m,h})$ to \eqref{eq.Lin-state_z}.
			\ForAll{$\eta \in \{\eta_1, \dots, \eta_M\} \subset\sph$}
			\State Compute the weak solution $\by_h^{\eta,k}:=\cG_h(\bu_h^k,L\eta)$ to \eqref{eq.State}.
			\State Use $\by_h^{\eta,k}$ to compute\footnote{whenever the radius is infinite, the subsequent computations are skipped} $\rho(\bu_h^k, \eta)$ and identify the support set $Q_h^{\rho}(\bu_h^k,\eta)$.
			\State Construct a measure $\mu_h^{\eta,k}$, for example using \eqref{eq:discretized-measure}.
			\State Use $\mu_h^{\eta,k}$ and $X^k_h$ to compute the weak solution $\bp_{h}^{\eta,k}$ to \eqref{eq:pz_measure_new}.
			\State Add the contribution 
			$-f_{\mathcal{R}}(\rho(\bu_h^k,\eta))
			b(\cdot,\cdot,\rho(\bu_h^k,\eta)L\eta) \bp_{h}^{\eta,k}$
			to $\vartheta_h^k$.
			\EndFor
			\State \textbf{Output:} The approximation $\vartheta_h^k/M$ of an element of $\pclarke J(\bu_h^k)$.
		\end{algorithmic}
	\end{algorithm}
	From Algorithm~\ref{alg:subgrad-estimate}, it is clear that---provided the decomposition \eqref{eq:easy-state-without-b-depending-on-z} is available and computations are streamlined as described above---each subgradient involves solving one PDE for the state, namely for $\cG_h(\bu_h^k,0)$, and one adjoint PDE for each of the $M$ directions $\eta$ on the unit sphere $\sph$. Indeed, $b$ being independent of $z$ is equivalent to $b_i \equiv 0$ for all $i=1, \dots, m$, meaning that $X_h^k$ does not depend on the control and its components can be computed (once) in advance.

	\subsection{Approximation of the subdifferential for the lookback problem}
	For the lookback problem in Section~\ref{sec:numerics-lookback}, we use the representation in 
	Theorem~\ref{thm:subdifferential-lookback-measure-adjoint-form}. 
	As in \eqref{eq:discretized-measure}, we may choose the uniform measure on the discrete active set:
	\begin{equation}    
		\label{eq:discretized-measure-lookback}
		\mu_{z,h}^{k} = \frac{1}{|M_{z,h}(\bu_h^k)|}\sum_{i=1}^{|M_{z,h}(\bu_h^k)|} \delta_{(t_i,x_i)}, \quad (t_i,x_i) \in M_{z,h}(\bu_h^k).
	\end{equation}
	Here, $M_{z,h}(\bu_h^k)$ denotes the discretization of the support set $M_z(\bu_h^k)$ and $|M_{z,h}(\bu_h^k)|$ denotes its cardinality. 
	
	\begin{algorithm}[ht]
		\caption{Approximation of a subgradient of the lookback objective}
		\label{alg:subgrad-estimate-robust}
		\begin{algorithmic}[]
			\State \textbf{Input:} A given discretized control $\bu_h^k$.
			\State \textbf{Initialize:} Subgradient $\vartheta_h^k:=0$.
			\ForAll{$z \in \{z_1, \dots, z_M\} \subset \frk{Z}$}
			\State Compute the weak solution $\by_{z,h}^k := \mathcal{G}_h(\bu_h^k,z)$ to \eqref{eq.State}.
			\EndFor
			\State Use $\{\by_{z_j,h}^k\}_{j=1}^M$ to identify the
			sampled active set $M_h(\bu_h^k)$ and its projection
			$\pi(M_h(\bu_h^k))$.
			\ForAll{$z \in \pi(M_h(\bu_h^k)) \subset \frk{Z}$}
			\State Construct $\mu_{z,h}^{k}$, for example using \eqref{eq:discretized-measure-lookback}.
			\State Use $\mu_{z,h}^{k}$ to compute the weak solution $\bp_{z,h}^k$ to \eqref{eq:pz_measure_lookback}.
			\State Add $b(\cdot,\cdot,z) \bp_{z,h}^k$ to $\vartheta_h^k$.
			\EndFor
			\State \textbf{Output:} The approximation
			$\vartheta_h^k/|\pi(M_h(\bu_h^k))|$ of an element of
			$\pclarke\Phi(\bu_h^k)$.
		\end{algorithmic}
	\end{algorithm}
	
	The method for computing the subdifferential is summarized in Algorithm~\ref{alg:subgrad-estimate-robust}. We recall that the projection $\pi$ onto $\frk{Z}$ is defined by $\pi(t,x,z) =z$ for $(t,x,z) \in \overline{Q}\times\frk{Z}$. Instead of solving $M$ state and adjoint PDEs for the set of samples in $\frk{Z}$, we can take advantage of the disintegration of the measure as shown in Theorem~\ref{thm:subdifferential-lookback-measure-adjoint-form}. In particular, $M$ PDE solves are needed for the state, and from this, the set $M_{z,h}(\bu_h^k)$ of support points can be identified. Note that only those samples $z \in \pi(M_h(\bu_h^k))$ are needed. Further, the aggregation principle allows for the solving of a single adjoint equation \eqref{eq:pz_measure_lookback} for each sample $z \in \pi(M_h(\bu_h^k))$ instead of possibly many adjoints (one for each $(t,x) \in M_{z,h}(\bu_h^k))$. Depending on the nature of the problem, the second for loop could amount to a single adjoint solve if this set is a singleton, i.e., if $|\pi(M_h(\bu_h^k))|=1.$

	\subsection{Projected subgradient method}
	In this section, we describe the projected subgradient method
	for the case when the control belongs to $L^2(Q)$ and the
	control constraint set $\mathcal{U}$ is convex.
	Given a locally Lipschitz objective function
	$\cF\colon L^2(Q)\to\R$, we consider the generic
	minimization problem
	$$
	\min_{\bu\in\cU}\,\cF(\bu).
	$$
	This covers both the probust problem $(\cPp)$ with
	$\mathcal{F}:=-\Jp$,
	and the lookback problem $(\cPr)$ with
	$\mathcal{F}:=\Jr$.
	Since $\cU$ is closed and convex, the metric projection
	$$
	P_{\cU}(\bu):=
	\operatorname*{argmin}_{\bv\in\cU}\|\bu-\bv\|_{L^2(Q)}
	$$
	is well-defined and single-valued.
	Algorithm~\ref{alg:PSM} summarizes the steps for the minimization problem; for simplicity, we omit explicit reference to the discretization.
	
	\begin{algorithm}[ht]
		\caption{Projected subgradient method}
		\label{alg:PSM}
		\begin{algorithmic}[]
			\State \textbf{Input:} A given control $\bu^1\in\cU$,
			a step-size policy $\{\tau_k\}$, and a locally Lipschitz
			objective $\mathcal{F}\colon L^2(Q)\to\R$.
			\For{$k=1,2,\dots$}
			\If{$0\in\pclarke \mathcal{F}(\bu^k)+N_{\cU}(\bu^k)$}
			\State stop; $\bu^k$ is a stationary point.
			\Else
			\State Choose a subgradient $\vartheta^k\in\pclarke \mathcal{F}(\bu^k)$.
			\State Define $\bu^{k+1}:=P_{\cU}(\bu^k-\tau_k\vartheta^k)$.
			\EndIf
			\EndFor
		\end{algorithmic}
	\end{algorithm}
	For convex problems on Hilbert spaces, weak convergence of the iterates to a global minimum is shown under certain conditions on the step-size in \cite{Alber1998}. In the case of strongly convex problems, strong convergence can be shown.
	A rigorous convergence analysis of Algorithm~\ref{alg:PSM}, particularly for nonconvex problems, is beyond the scope of this paper.

	\subsection{Test problem}
	We construct a deterministic reference state whose maximum is attained on a set of positive measure. This makes the role of the measure in the adjoint equation visible.
	
\begin{figure}
		\centering
		\includegraphics[height=6cm]{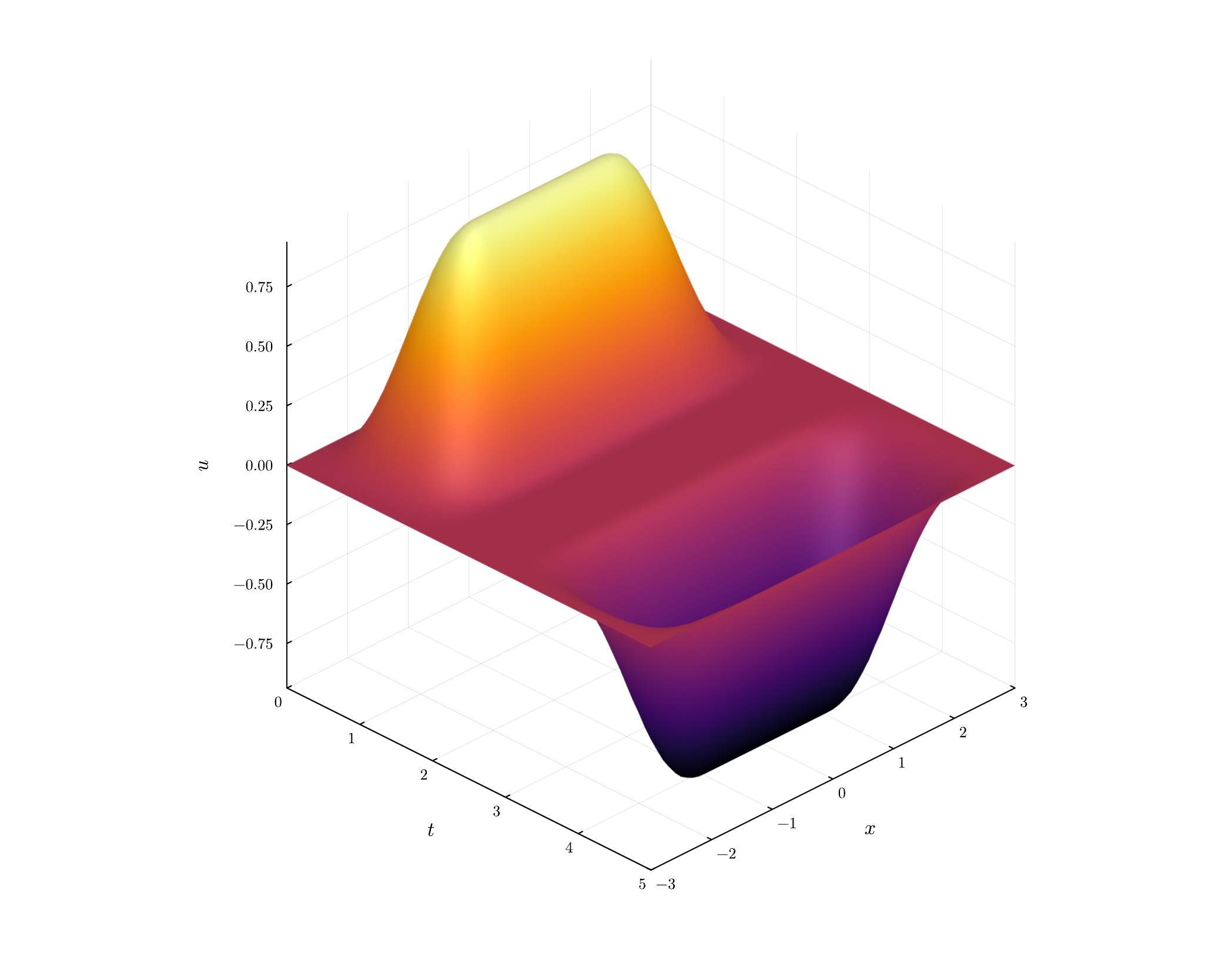}
		\includegraphics[height=6cm]{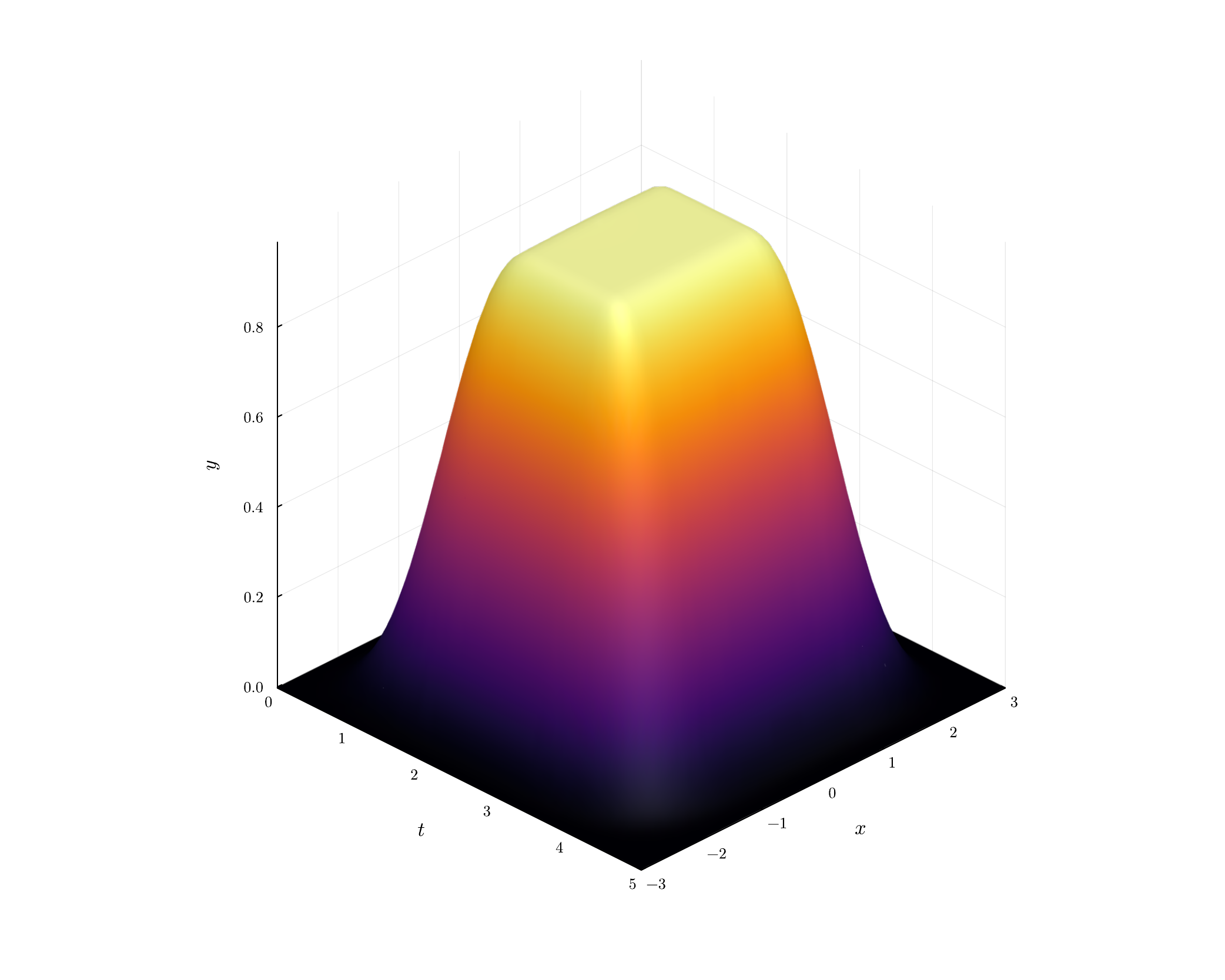}
		\caption{Left: Reference control $\bu$ defined by \eqref{eq:reference-control-numerics}. Right: Corresponding deterministic state $\by$ defined by \eqref{eq:initial-state-numerics}.}
		\label{fig:initial-control-and-state}
	\end{figure}

	In all experiments, we consider a state equation with homogeneous Dirichlet boundary conditions and noise distributed over the domain:
	\begin{equation}
		\label{eq:state-equation-example}
		\begin{cases}
			\partial_t \by(t,x)    = \partial_{xx} \by(t,x)+  
			\bu(t,x) + f(t,x,z), \quad &\text{in $(0,5)\times(-3,3)$},\\
			\by(t,x) = 0 \quad &\text{on $ (0,5)\times \{-3,3 \}$},\\
			\by(0,x) =0, \quad &\text{in $(-3,3)$}.
		\end{cases}
	\end{equation}
	We define a twice continuously differentiable function
	\[
	F(s):=
	\begin{cases}
		0, \quad & s \leq -1,\\
		\frac{15}{16}\left(s - \frac{2}{3}s^3 + \frac 1 5s^5 + \frac{8}{15}\right), & s \in (-1,1),\\
		1, \quad & s \geq 1,
	\end{cases}
	\]
	and make the following ansatz for the desired state:
	\begin{equation}
		\label{eq:initial-state-numerics}
		\by(t,x) = (F(x+2)-F(x-2))\cdot(F(t-1)-F(t-4)).
	\end{equation}
	This function is twice continuously differentiable, vanishes on the boundary of $Q = (0,5)\times (-3,3)$, and achieves its maximum value (of one) on the plateau $[2,3]\times[-1,1]$. We define the reference control
	\begin{equation}
		\label{eq:reference-control-numerics}
		\bu(t,x) := (F(x+2)-F(x-2))\cdot (F'(t-1)-F'(t-4)).
	\end{equation}
	and the additive term
	\begin{equation}
		\label{eq:f0-numerics}
		f_0(t,x) := (F''(x+2)-F''(x-2))(F(t-4)-F(t-1)).
	\end{equation}
	Note that with $z_i = 0$, the equation \eqref{eq:state-equation-example} is satisfied by this control and state, with $\by \leq 1$. Both are shown in Figure~\ref{fig:initial-control-and-state}.
	
	For all results, we use the following problem data: 
	\begin{equation}
		\label{eq:problem-data-common}
		\begin{aligned}
			&N=1, \ Q=(0,5)\times(-3,3),\ U=[-5,5],  \\
			&\ell(t,x,u) = \tfrac{\gamma}{2}(u-\bu_d(t,x))^2,   \gamma=10^{-3}, \\
			& a \equiv 0, \, b_0 \equiv 1, \, b_i \equiv 0 \,(i=1, \dots, m=16),\\
			&y_d \text{ given by \eqref{eq:initial-state-numerics}}, \bu_d \text{ given by \eqref{eq:reference-control-numerics}},\\
			& g_i \equiv 0 \, (i=0, \dots,m), \, f_0 \text{ given by \eqref{eq:f0-numerics}},\\
			&f_k(t,x) = \phi_{k_t}(t)\phi_{k_x}(x),
		\end{aligned}
	\end{equation} 
	where for $f_k$, we define the basis functions $\phi_{k_t}(t) \in \{\sin(2k_t\pi t/5),\cos(2k_t \pi t/5) \}$ and $\phi_{k_x}(x)\in \{\sin(k_x\pi x/3),\cos(k_x \pi x/3) \}$ with $(k_t,k_x) \in \{(1,1),(1,2),(2,1),(2,2) \}$. 
	The running cost $\ell$ serves as a regularizer for the control around the deterministic reference \eqref{eq:reference-control-numerics}. 
	\begin{remark}
		In the one-dimensional setting $N=1$, the domain
		$\cO=(-3,3)$ is an open interval whose boundary
		consists of two points. The regularity assumption
		$C^{2,\beta}$ on $\partial\cO$ imposed in
		Section~\ref{sec:problem-statement} is trivially
		satisfied, and  $s=2>N/2+1=3/2$, so that the results of Section 3 apply. 
	\end{remark}
	\subsection{Numerical results for the probust problem}
	\label{sec:numerics-probust}
	We consider a particular instance of problem $(\cPp)$ with \eqref{eq:problem-data-common} and
	\begin{equation}
		\label{eq:problem-data}
		\begin{aligned}
			&\Psi(t,x,y,z)=y-\alpha,\  \alpha=1,\ \Sigma_{i,j} = 0.9^{|i-j|} \,(i,j=1, \dots, m).
		\end{aligned}
	\end{equation}
	The coefficients of the terms $f_i$ in \eqref{eq:problem-data-common}
	form a centered Gaussian vector $\xi$ with covariance matrix $\Sigma$.
	All (nondeterministic) samples were generated in Julia with seed 1234.
	
\begin{figure}[t]
		\centering
		\begin{subfigure}[t]{0.48\textwidth}
			\centering
			\includegraphics[width=\textwidth]{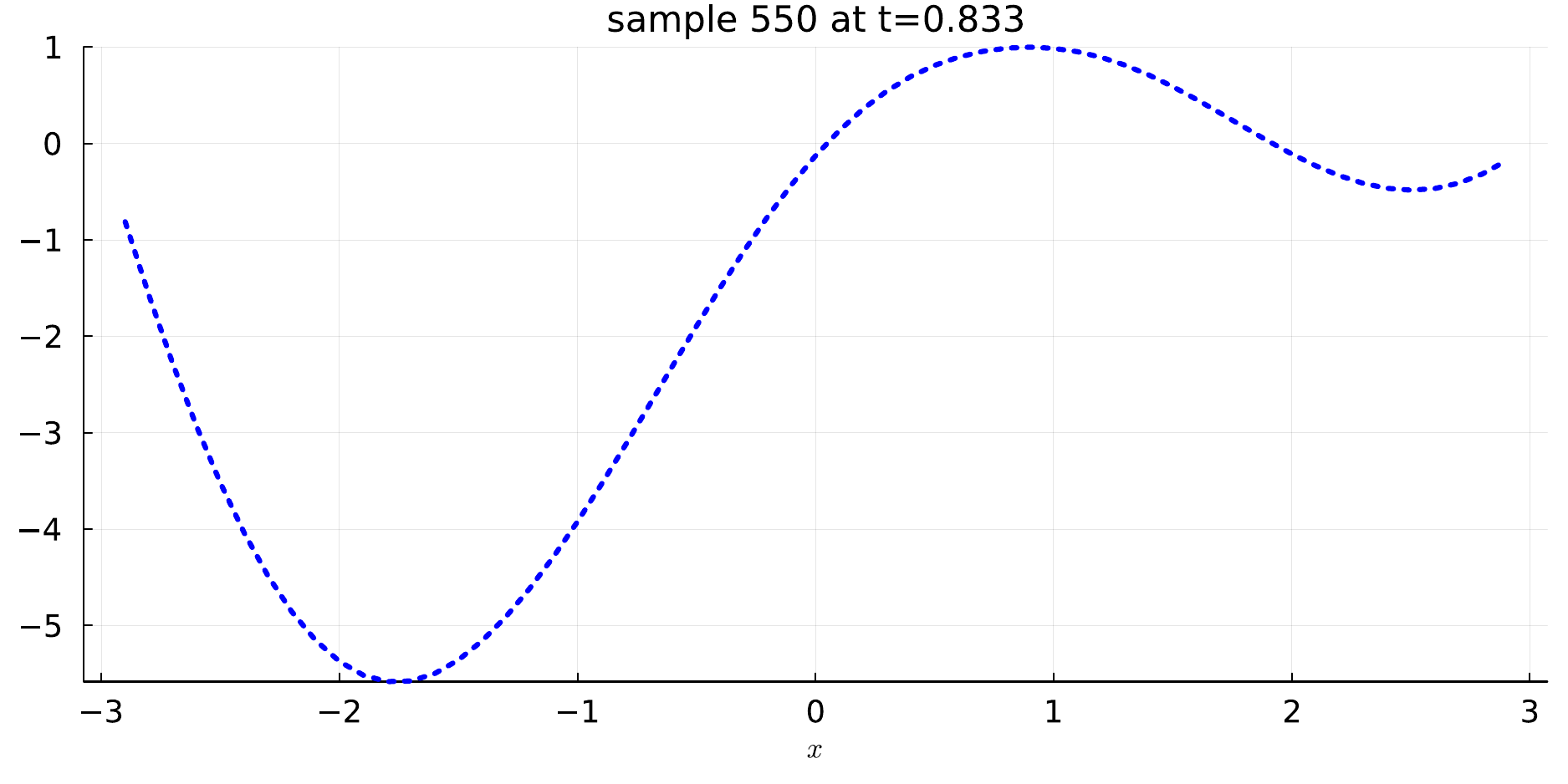}
			\vspace{0.5em}
			\includegraphics[width=\textwidth]{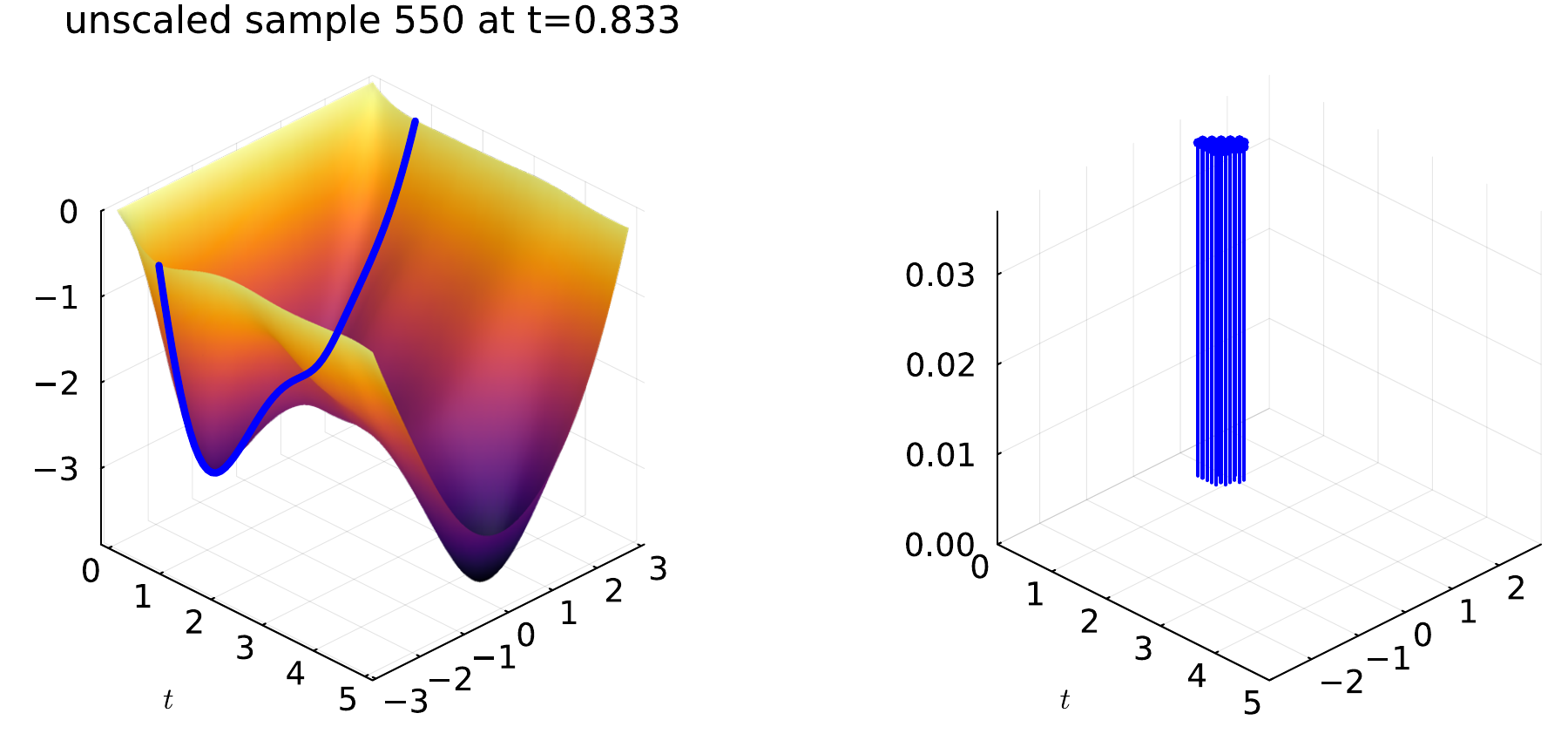}
			\caption{Sample $\eta_1$}
		\end{subfigure}
		\hfill
		\begin{subfigure}[t]{0.48\textwidth}
			\centering
			\includegraphics[width=\textwidth]{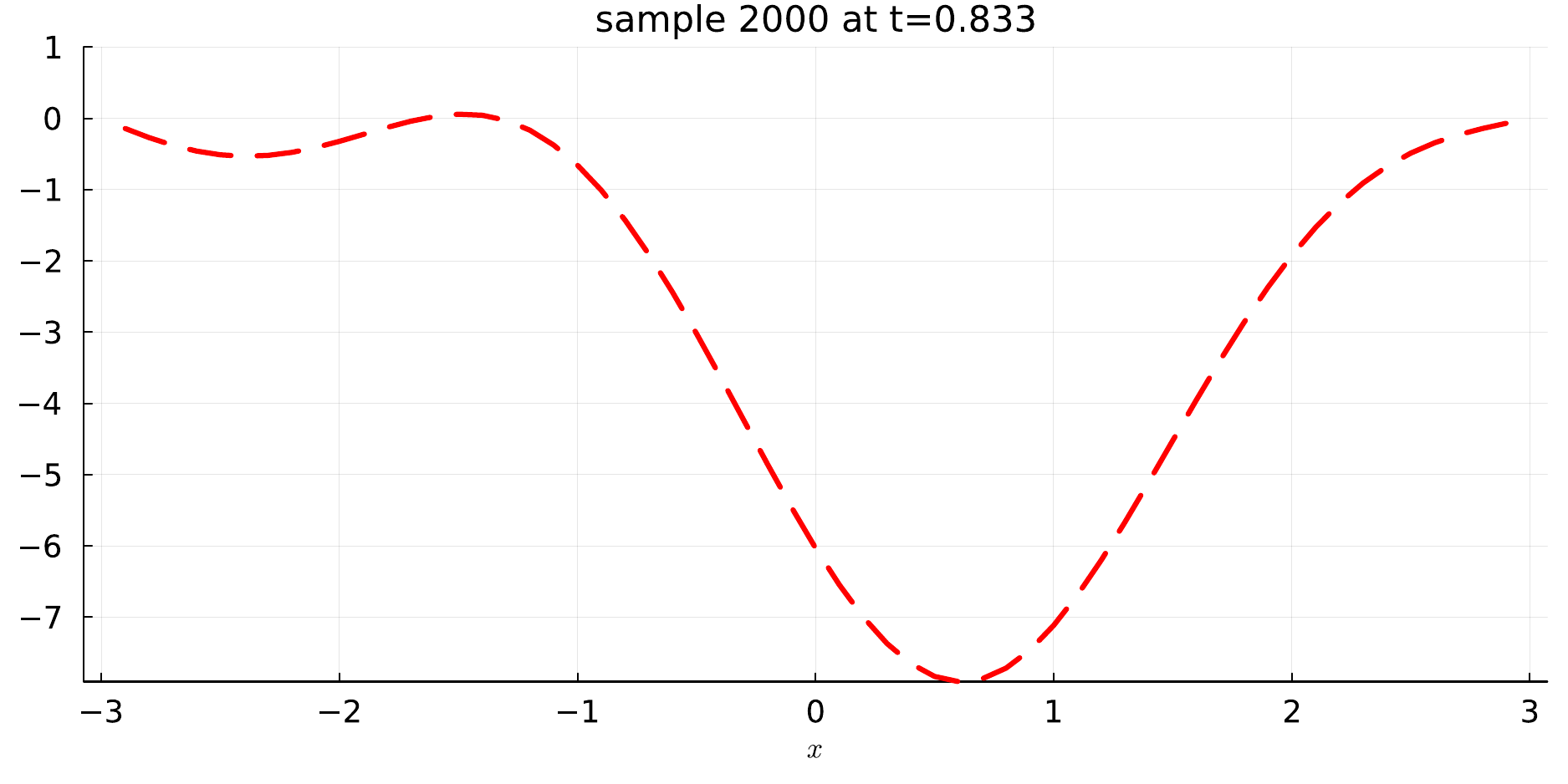}
			\vspace{0.5em}
			\includegraphics[width=\textwidth]{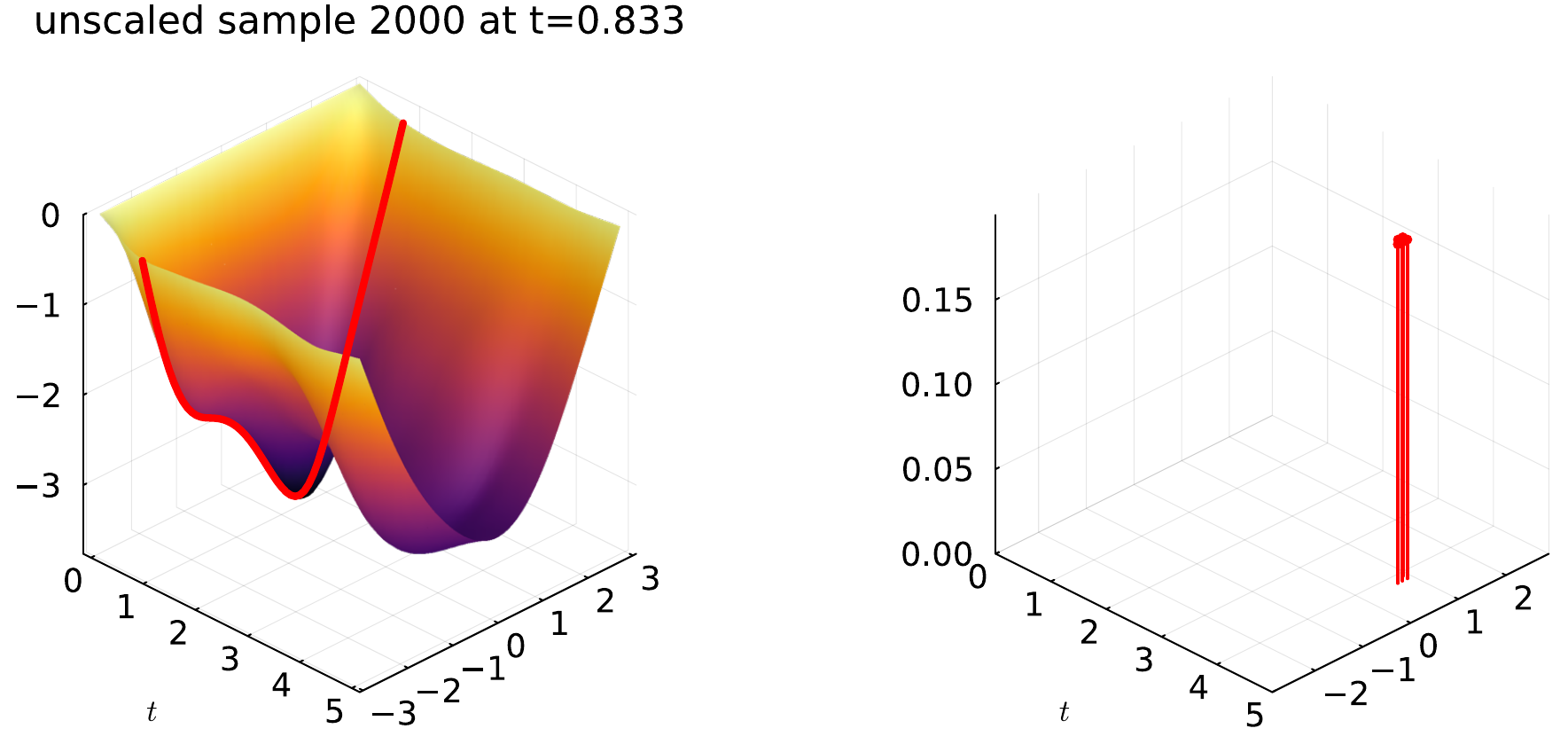}
			\caption{Sample $\eta_2$}
		\end{subfigure}
		\caption{Comparison at fixed time $t^*=0.833$. For two samples $\eta_1$ and $\eta_2$ (left and right), the top panels display $\mathcal{G}(\bu,\rho(\bu,\eta)L\eta)(t^*,\cdot)$. The left plot in the lower panels shows the surface plot of $\by_{L\eta}^{\bu} = \cG(\bu,L\eta)$ for $t=t^*$ and the given sample $\eta$. The right plot in the lower panels shows the measure associated with the sample. For sample $\eta_1$, the measure has multiple components, one of which is located at $t^*$. The transformed $\mathcal{G}(\bu,\rho(\bu,\eta_1)L\eta_1)(t^*,\cdot)$ achieves its maximum (of one) at this location. For sample $\eta_2$, the measure is not located at $t^*$ and the transformed  $\mathcal{G}(\bu,\rho(\bu,\eta_2)L\eta_2)$ does not reach the value one there.}
		\label{fig:rho_compare}
	\end{figure}

	Discretized solutions $\bu_h^k$ were computed using Algorithm~\ref{alg:PSM} with subgradients obtained using Algorithm~\ref{alg:subgrad-estimate} and with the following choices:
	\begin{equation}
		\label{eq:optimization-data}
		\begin{aligned} 
			M = 4096, \tau_k \equiv 40, \, \bu_h^1\equiv 0.
		\end{aligned}
	\end{equation}
	The $M$ refers to the number of samples used to approximate 
	the probability function in Algorithm~\ref{alg:subgrad-estimate}. 
	To generate samples in the unit sphere $\mathbb{S}^{m-1}$, we use a quasi-Monte Carlo (QMC) 
	sequence, normalized to the unit sphere and paired with their antithetic directions; 
	the Cholesky factor $L$ of $\Sigma$ enters through the vectors $L\eta$. 
	For each grid point $(t_j,x_i)$ such that
	$X_h(t_j,x_i)\cdot L\eta>0$, we compute
	$\rho_{ij} = (\alpha-\cG_h(\bu_h^k,0)(t_j,x_i))/(X_h(t_j,x_i)\cdot L\eta).
	$
	We then set $
	\rho(\bu_h^k,\eta)=\min_{i,j}\rho_{ij}.
	$
	The active set $Q_h^\rho(\bu_h^k,\eta)$ is approximated by
	the grid points satisfying
	$\left|\rho_{ij}-\rho(\bu_h^k,\eta)\right|\leq10^{-1}.
	$
	In practice, 
	these additional grid points enlarge the support of the measure in the adjoint 
	equation; this appeared to have a regularizing effect in the computations and improved efficiency. 
	Figure~\ref{fig:rho_compare} shows an example of the computation of the quantity $\mathcal{G}_h(\bu_h^k,rL\eta)$ and $\rho(\bu_h^k,\eta)$.  

\begin{figure}
		\centering\includegraphics[width=0.7\linewidth]{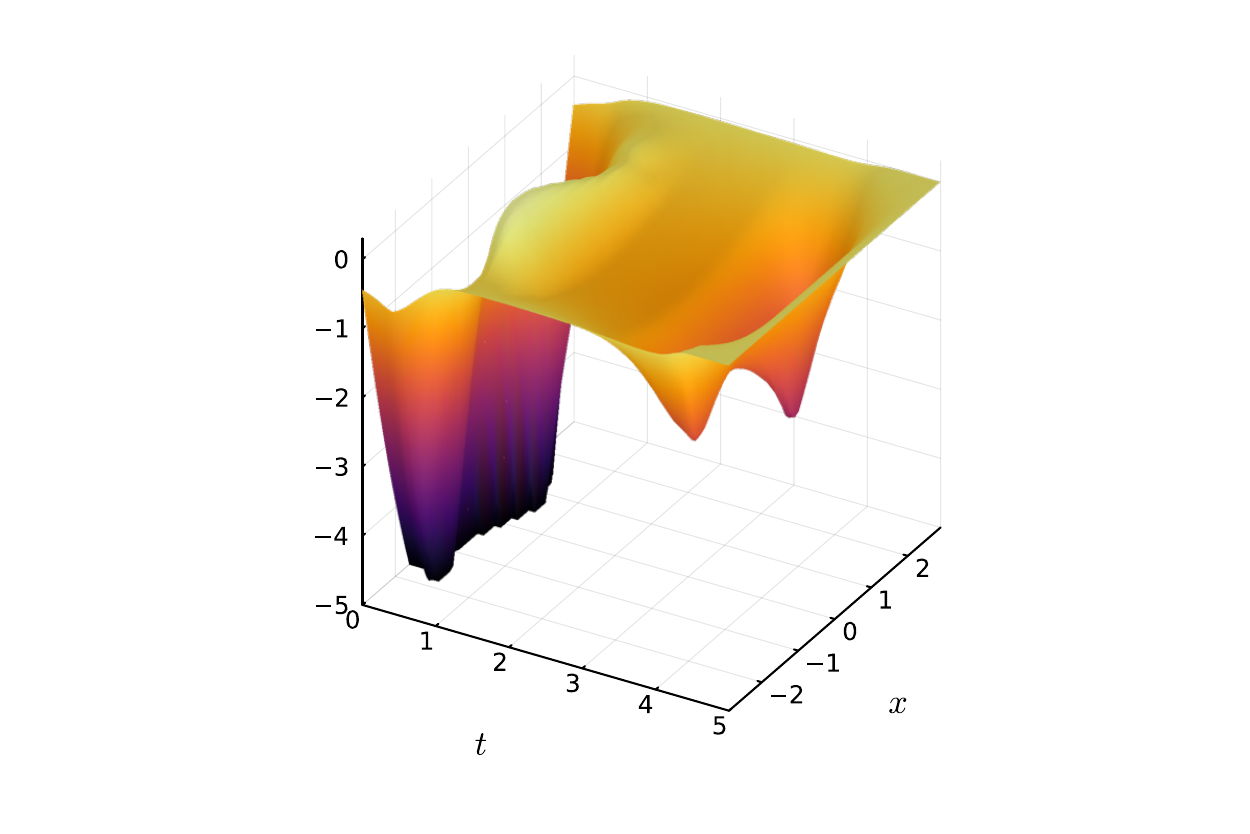}
		\caption{Image of the final control for the case $\sigma=0.9$.}
		\label{fig:u_final}
	\end{figure}

	For the instance \eqref{eq:problem-data}, we have $\Psi'_y = 1$ and $\Psi'_z = 0$, so that
	the weight \eqref{eq:weight-ww} reduces to
	$\varphi_\ww(t,x) = 1/\big(X^{\bu}(t,x)^{\sf T} L\ww\big)$, which is positive on
	$Q^\rho(\bu,\ww)$ by \eqref{eq:denominator}. The adjoint equation
	\eqref{eq:pz_measure_new} then reads
	\begin{equation}
		\label{eq:adjoint-numerical-example}
		\begin{alignedat}{2}
			- \partial_t \bp_\ww(t,x) & = \partial_{xx} \bp_\ww(t,x)
			+ \frac{\mu^\ww\vert_{Q}}{X^{\bu}(t,x)^{\sf T} L\ww}, \quad &&\text{in $Q$},\\
			\bp_\ww(t,x) &= 0 \quad &&\text{on $\Sigma_Q$},\\
			\bp_\ww(T,x) &= \frac{\mu^\ww \vert_{\{T\}\times \cO}}{X^{\bu}(T,x)^{\sf T} L\ww},
			\quad &&\text{in $\cO$}.
		\end{alignedat}
	\end{equation}
	Unless otherwise noted, the measure used in  \eqref{eq:adjoint-numerical-example} is constructed as in \eqref{eq:discretized-measure}. Computations were run until the iteration $K$ such that
	\[
	\big\|\bu_h^K-P_{\cU}\big(\bu_h^K+\vartheta_h^K-\ell_u'(\cdot,\cdot,\bu_h^K)\big)\big\|_{L^2(Q)}
	<10^{-5},
	\]
	where the element $\vartheta_h^K$ of $\pclarke J(\bu_h^K)$ is computed by Algorithm~\ref{alg:subgrad-estimate}. 
	The final control is displayed in Figure~\ref{fig:u_final}.
	
	\paragraph{Variance reduction using the radial representation}
	
\begin{figure}
		\centering
		\includegraphics[width=0.7\linewidth]{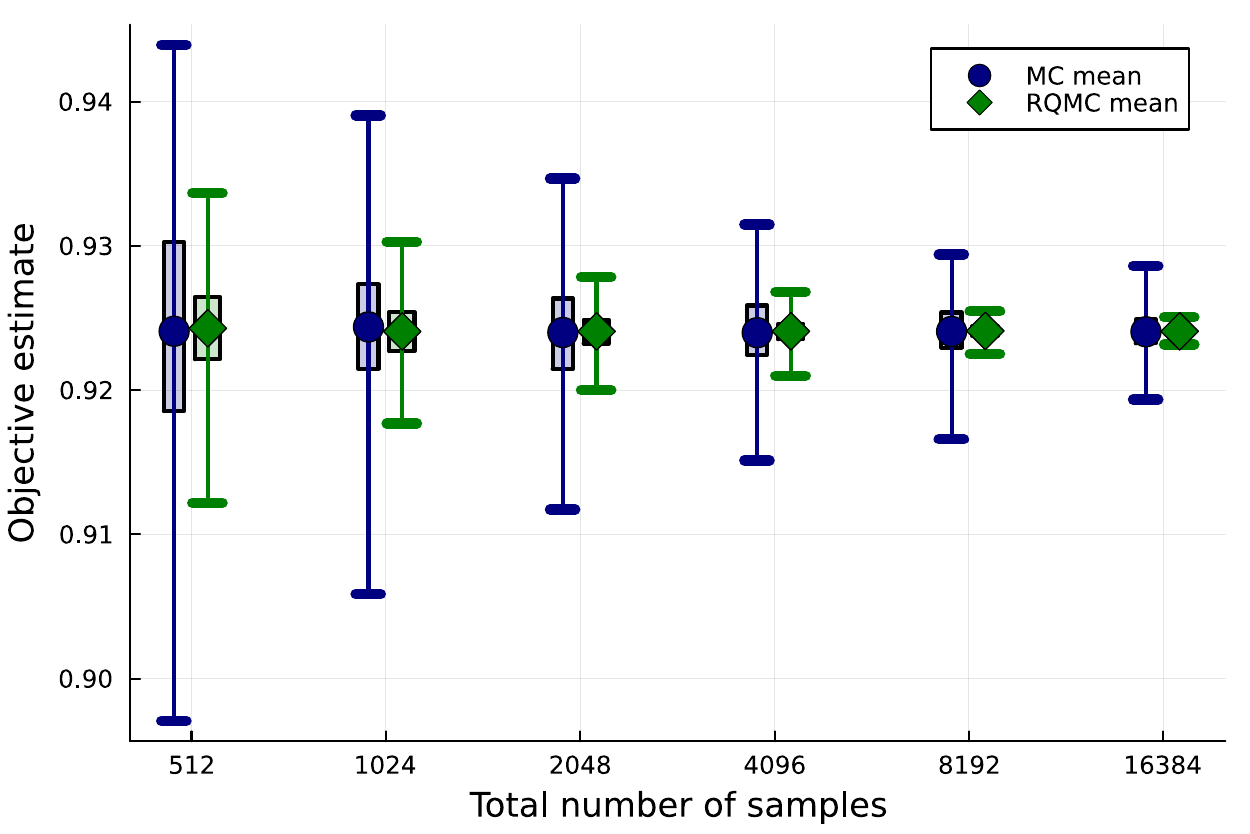}
		\caption{RQMC and MC estimates over 1{,}000 replications. The markers and whiskers show the mean and the full range. The boxes represent the values from quartile one to three.}
		\label{fig:QMC-vs-MC}
	\end{figure}

	We investigate the variance reduction obtained by combining the spherical-radial decomposition with quasi-Monte Carlo sampling, relative to standard Monte Carlo (MC) sampling. To make a fair comparison of our sampling method with MC, we randomize the QMC sequence and evaluate the objective function for the optimized control displayed in Figure~\ref{fig:u_final} using increasing sample sizes. For each sample size, we perform 1{,}000 independent replications. The MC estimator uses independent Gaussian samples with seed (5678), while the spherical-radial randomized quasi-Monte Carlo (RQMC) estimator uses independently Owen-scrambled Sobol sequences with seed (1234). Figure~\ref{fig:QMC-vs-MC} shows the resulting distributions of the objective estimates and demonstrates a clear reduction in estimator variability for the spherical-radial RQMC method. This variance reduction comes in addition to the natural variance reduction inherent to the use of the spherical radial decomposition, see e.g., \cite{Henrion_Stadler_Wechsung_2025,vanAckooij_Perez-Aros_2026}.
	
\begin{figure}
		\centering
		\includegraphics[height=7cm]{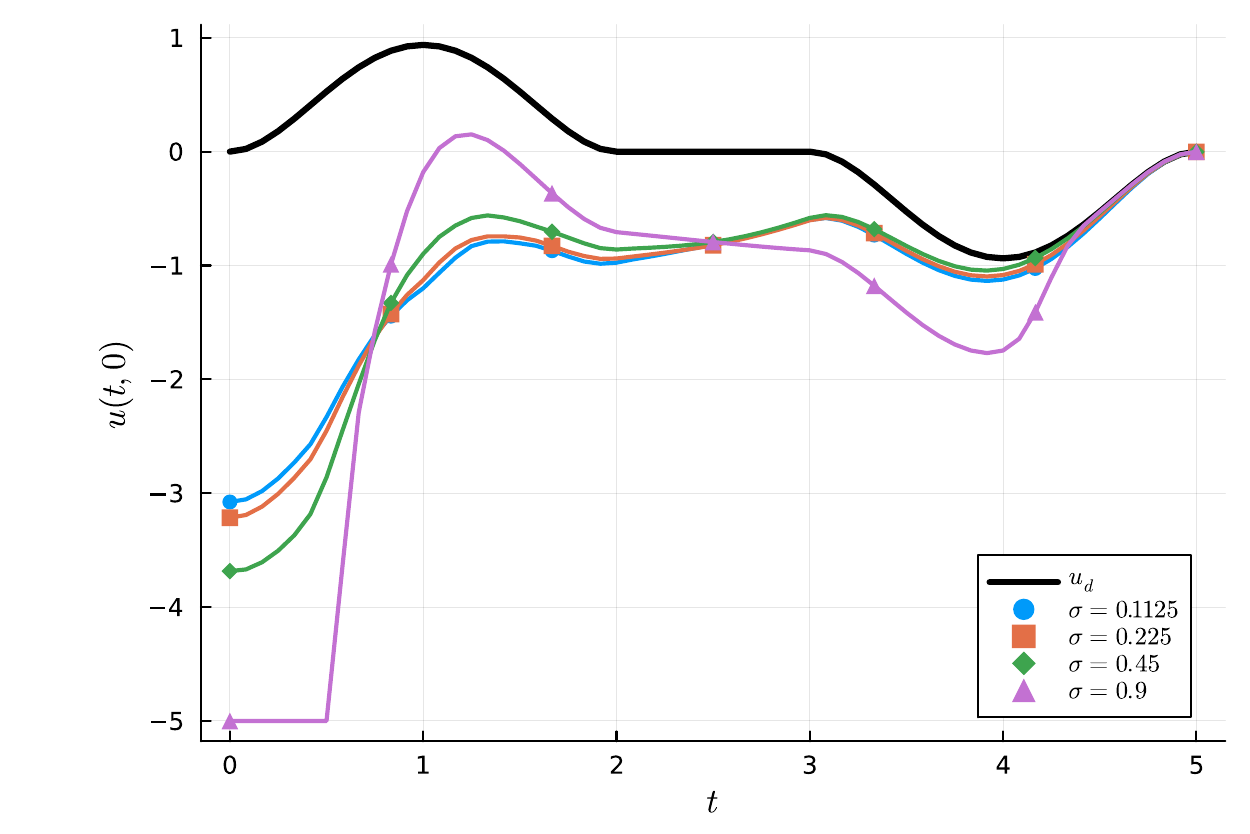}
		\caption{A cross-section of the   control at $x=0$ for different values of $\sigma$.}
		\label{fig:control-with-different-variance}
	\end{figure}

	\paragraph{Impact of noise}
	The next experiment investigates how the control is affected by increasing correlation. 
	The covariance matrix from \eqref{eq:problem-data} is modified so that $\Sigma_{i,j} = \sigma^{|i-j|}$ for $\,(i,j=1, \dots, m)$ and $\sigma \in \{0.1125, 0.225, 0.45, 0.9\}.$ 
	The limiting choice $\sigma=1$
	is excluded because the matrix is then singular.
	Figure~\ref{fig:control-with-different-variance} compares the optimized
	controls at $x=0$ with the deterministic reference $u_d$. 
	The deterministic reference control $u_d$ from \eqref{eq:reference-control-numerics} is 
	shown as a solid line, while the optimized controls corresponding to the different values of $\sigma$ 
	are shown as dotted lines. 
	We expect that, in order to keep the state below 
	the threshold $\alpha=1$ with high probability, the deterministic control \eqref{eq:reference-control-numerics} needs to be 
	reduced on the first half of the time interval. 
	This reduction can be seen clearly in the plot, although the dependence on $\sigma$ is not monotone. 
	Table~\ref{table:noise-increasing} shows that the number of iterations needed to converge 
	(with the given tolerance $10^{-6}$) are similar for all four values of $\sigma$, while the final probability decreases as $\sigma$ increases.
	\begin{table}[ht]
		\centering
		\begin{tabular}{c|cccc}
			\hline
			$\sigma$ & 0.1125 & 0.225 & 0.45 & 0.9 \\
			\hline
			Number $K$ of iterations & 132 & 121 & 138 & 144 \\
			Probability $J(\bu_h^K)$ & 0.993774 & 0.993451 & 0.992185 & 0.972007 \\
			\hline
		\end{tabular}
		\caption{Number of iterations and final probability for different $\sigma$.}
		\label{table:noise-increasing}
	\end{table}
	
\begin{figure}
		\hspace{-1cm}
		\includegraphics[height=7cm]{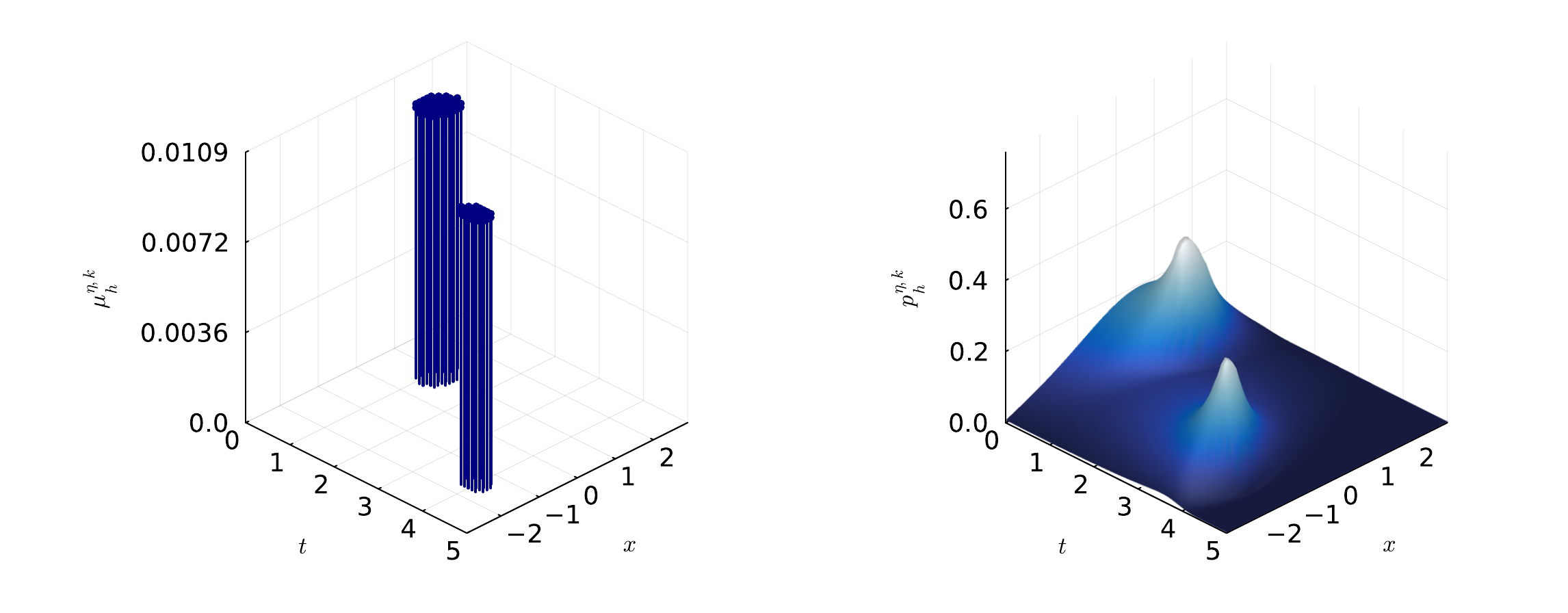}
		\caption{Measures (left) using the construction \eqref{eq:discretized-measure} and the adjoint (right).}
		\label{fig:measure-with-equal-weights}
	\end{figure}

\begin{figure}
		\hspace{-1cm}
		\includegraphics[height=7cm]{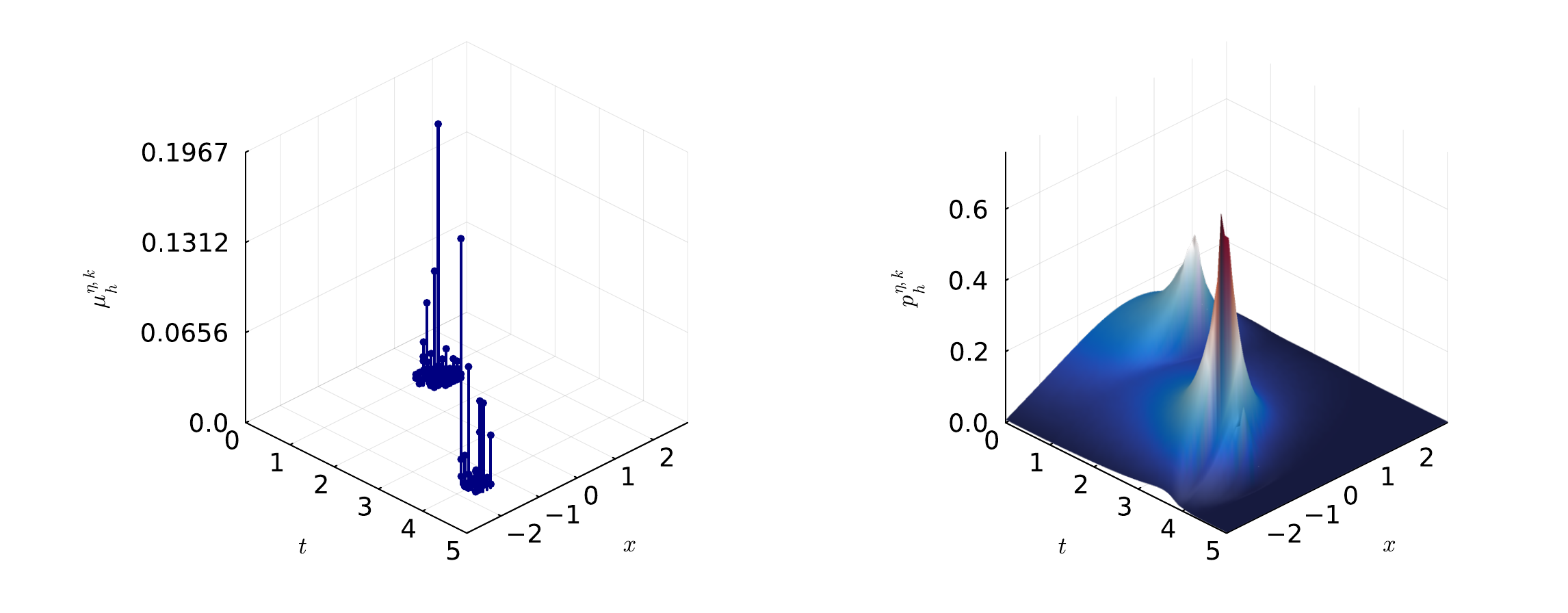}
		\caption{Measures (left) using a measure randomly generated according to the Dirichlet distribution and the adjoint (right).}
		\label{fig:measure-with-Dirichlet-construction}
	\end{figure}

	\paragraph{Choice of measure}
	The probability measure used in Algorithm~\ref{alg:subgrad-estimate} need not be constructed as in \eqref{eq:discretized-measure}. In Figure~\ref{fig:measure-with-equal-weights}, the measure $\mu_h^{\eta,k}$ using this construction and for a single sample $\eta$, as well as the corresponding adjoint state $\bp^{\eta,k}_{h}$ for this sample, is displayed for the first iterate $\bu^1$. This is compared to a probability measure with random weights (according to the Dirichlet distribution, with concentration parameters equal to 0.1) in Figure~\ref{fig:measure-with-Dirichlet-construction}. In the experiments, performance did not appear to be significantly impacted by the choice of measure.

	\subsection{Numerical results for the lookback problem}\label{sec:numerics-lookback}
	For the lookback problem $(\cPr)$, we use the problem data \eqref{eq:problem-data-common} and
	\begin{equation}
		\label{eq:problem-data-lookback}
		\begin{aligned}
			& \Psi(t,x,y,z)=\tfrac{1}{2}(y-y_d(t,x))^2, \qquad \frk{Z} =[-0.1,0.1]^m.
		\end{aligned}
	\end{equation}
	The parameter $z$, whose components are the coefficients of the terms $f_i$
	in~\eqref{eq:problem-data-common}, ranges over the set $\frk Z$ given in~\eqref{eq:problem-data-lookback}.  
	
	The following choices were used for the sample size, the step size used in Algorithm~\ref{alg:PSM}, and the initial control:
	\begin{equation}
		\label{eq:optimization-data_lookback}
		\begin{aligned} 
			M = 4096, \quad \tau_k = 3.0/k^{0.75}, \quad \bu^1 \equiv 0.
		\end{aligned}
	\end{equation}
	The $M$ samples are obtained using a QMC sequence.  The step size was obtained after tuning.
	The adjoint equation \eqref{eq:pz_measure_lookback} given the instance \eqref{eq:problem-data-lookback} is defined by 
	\begin{equation}
		\label{eq:adjoint-numerical-example-lookback}
		\begin{alignedat}{2}
			- \partial_t \bp_z^{\nu_z}(t,x)   & = \partial_{xx} \bp_z^{\nu_z}(t,x)+(\by_z^{\bu}(t,x) - y_d(t,x))\nu_z\vert_{Q}, \quad &&\text{in $Q$},\\
			\bp_z^{\nu_z}(t,x) &= 0 \quad &&\text{on $\Sigma_Q$},\\
			\bp_z^{\nu_z}(T,x) &=(\by_z^{\bu}(T,x) - y_d(T,x))\nu_z \vert_{\{T\}\times \cO}, \quad &&\text{in $\cO$}.
		\end{alignedat}
	\end{equation}
	The measure in \eqref{eq:adjoint-numerical-example-lookback} was constructed as in \eqref{eq:discretized-measure-lookback}. The support set $M_{z,h}(\bu_h^k)$ was approximated by all grid points $(t,x)$ such that $\Psi(t,x,\cG(\bu_h^k,z)(t,x),z) \geq 0.9\max_{(\tilde t,\tilde x)\in \overline{Q}}\Psi(\tilde t, \tilde x, \cG(\bu_h^k,z)(\tilde t, \tilde x),z)$, an approximation that had a regularizing effect in the computations.

\begin{figure}
		\centering \includegraphics[width=0.75\linewidth]{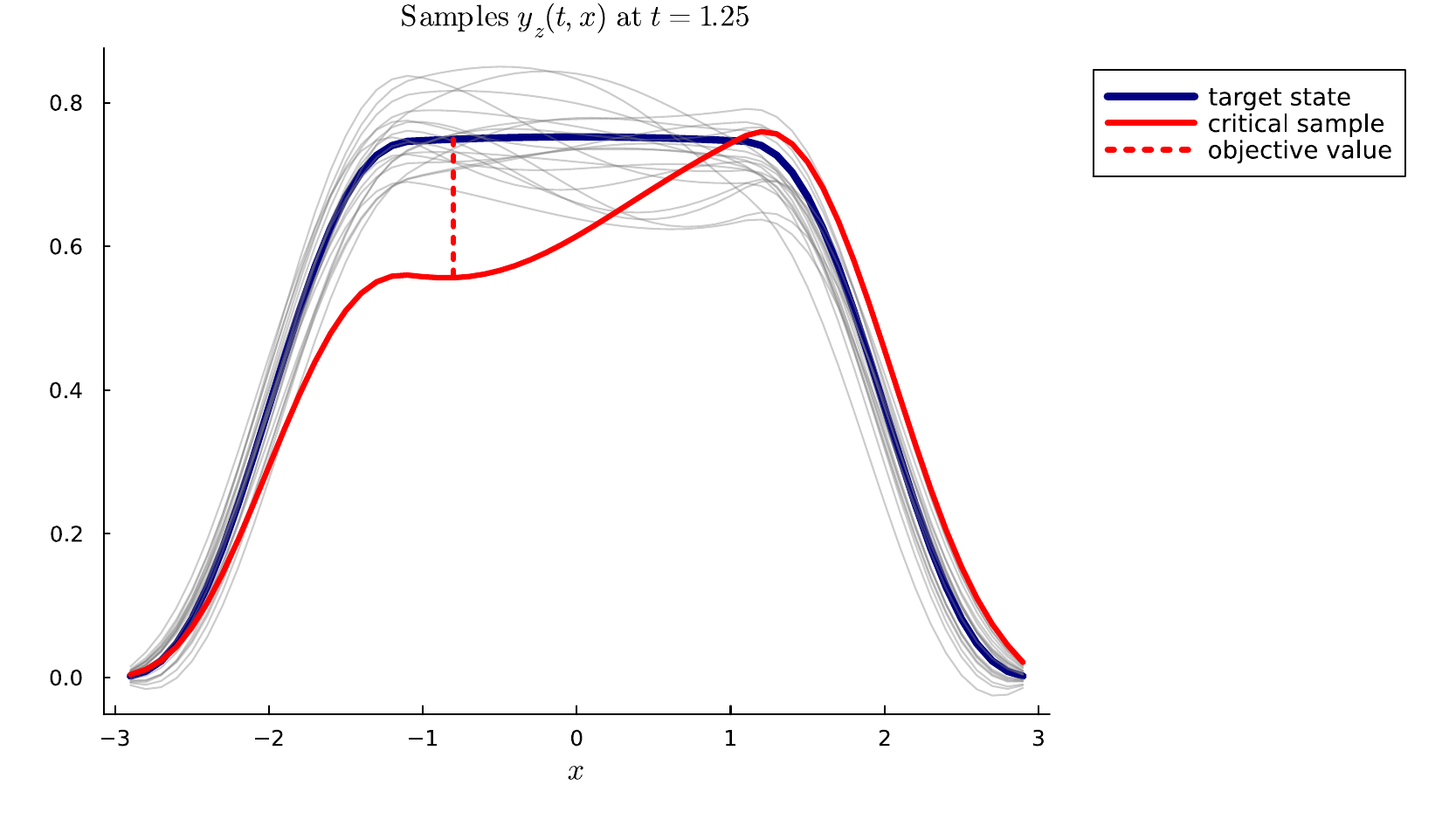}
		\caption{A selection of sample states corresponding to the optimal control, including the critical sample $z$ where the quantity $|\by_z^{\bu}(t,x)-y_d(t,x)|^2$ is maximized over $(t,x,z)$. The objective value (without the regularizing term) corresponds to the maximum squared deviation (dotted line) from the target state $y_d$. The image shows the time $t$ where the objective is maximal in the critical sample; the corresponding state is shown in red. }
		\label{fig:lookback-final-states}
	\end{figure}

	In this example, we observed in computations that the subdifferential did not reduce to a singleton over the course of the optimization. 
	For this reason, the termination condition requires modification, as it is not guaranteed that the constructed subgradient converges to zero. 
	We note that, after discretization, the set $M_h(\bu_h^k)$ contains finitely many triples $(t,x,z)$ where the function $(t,x,z) \mapsto \psi(t,x,\bu_h^k,z)$ 
	attains its maximum. To test for optimality, we periodically solve the optimization problem
	\begin{equation}
		\label{eq:min-measure-problem}
		\min_{\lambda \in \mathcal{P}(M_h(\bu_h^k))} \, \left\lVert \bu^k_h - P_{\mathcal{U}}(\bu^k_h-g^k)\right\rVert_{L^2(Q)}^2
	\end{equation}
	where 
	\[\lambda = (\lambda_z^{t,x})_{(t,x,z) \in M_h(\bu_h^k)}, 
	\quad g^k:=\sum_{(t,x,z)\in M_h(\bu_h^k)} 
	\lambda^{t,x}_zb(\cdot,\cdot,z)\bp_z^{t,x} + 
	\gamma(\bu_h^k-u_d).
	\] 
	Thus $\lambda$ is a probability measure on the discrete active set and $g^k$
	is the corresponding subgradient. This test uses the pointwise-adjoint formula
	of Lemma~\ref{lem:clarke-subdifferential} and is therefore computationally expensive, so we apply it only every ten
	iterations and use the aggregated formula of
	Theorem~\ref{thm:subdifferential-lookback-measure-adjoint-form} otherwise. 
	Let $\bar g^k$ denote $g^k$ evaluated at a solution $\bar{\lambda}$ of \eqref{eq:min-measure-problem}. We stop when
	$\| \bu_h^k-P_{\cU}(\bu_h^k-\bar g^k)\|_{L^2(Q)}
	<10^{-3}$. The algorithm terminated after 280 iterations. Figure~\ref{fig:lookback-final-states} shows sample states for the final control. 
	
	\bmhead{Acknowledgements}
	The authors are thankful to René Henrion for discussions on this paper. The second and third author gratefully acknowledge funding by Fondation Math\'{e}matique Jacques Hadamard [Gaspard Monge Program for Optimization, Operations Research, and their interactions with Data Sciences]. The third author acknowledges support by ANR (grant “ANR-22-CE40-0010 COSS”).
	\bibliography{references}
	
\end{document}